\documentclass[a4paper,12pt,oneside,nosumlimits]{amsart}
\usepackage[english]{babel}
\usepackage{amssymb, amsmath}
\usepackage{nicefrac}

\usepackage{enumerate}
\usepackage{tikz}
\usepackage[all]{xy}
\usepackage{hyperref}
\usepackage{geometry}

\usepackage{xcolor}

\numberwithin{equation}{section}

\let\originalleft\left
\let\originalright\right
\renewcommand{\left}{\mathopen{}\mathclose\bgroup\originalleft}
\renewcommand{\right}{\aftergroup\egroup\originalright}
\theoremstyle{plain}
\newtheorem{thm}{Theorem}[section]
\newtheorem{lem}[thm]{Lemma}
\newtheorem{prop}[thm]{Proposition}
\newtheorem{cor}[thm]{Corollary}
\newtheorem{quest}[thm]{Question}

\newtheorem{thmABC}{Theorem}

\newtheorem{proABC}[thmABC]{Proposition}

\theoremstyle{definition}
\newtheorem{defn}[thm]{Definition}
\newtheorem{ex}[thm]{Example}

\theoremstyle{plain}

\theoremstyle{remark}
\newtheorem*{rmk-no-number}{Remark}

\DeclareMathOperator{\Aut}{Aut}
\DeclareMathOperator{\Inn}{Inn}
\DeclareMathOperator{\Out}{Out}
\DeclareMathOperator{\lr}{lr}
\DeclareMathOperator{\pvr}{pvr}

\DeclareMathOperator{\SL}{SL}
\DeclareMathOperator{\GL}{GL}

\DeclareMathOperator{\St}{St}

\newcommand{\Z}{\mathbb{Z}}
\newcommand{\Q}{\mathbb{Q}}
\newcommand{\F}{\mathbb{F}}
\newcommand{\N}{\mathbb{N}}

\newcommand{\dif}{\mathrm{d}}

\def\defeq{\mathrel{\mathop:}=}

\title[Profinite groups of finite probabilistic virtual
rank]{Profinite groups of finite probabilistic virtual rank and
  automorphism orbit thinness}

\author[B. Klopsch]{Benjamin Klopsch}
\address{Benjamin Klopsch: Heinrich-Heine-Universitat D\"usseldorf, Mathematisch-Natur\-wissen\-schaft\-liche Fakult\"at, Mathematisches Institut}
\email{klopsch@math.uni-duesseldorf.de}
\author[M. Vannacci]{Matteo Vannacci}
\address{Matteo Vannacci: Dipartimento di Matematica `Ulisse Dini', Universit\`a degli Studi di Firenze, Viale Morgagni 67/A, 50134 Firenze, Italy}
\email{matteo.vannacci@unifi.it}
\author[D. Veronelli]{Davide Veronelli}
\address{Davide Veronelli }
\email{veronelli.davide@gmail.com}


\thanks{AI Declaration: No artificial intelligence tools were used by
  the authors to generate scholarly content or to support manuscript
  preparation.  Indeed, nearly all work was carried out well before
  such tools became available and started impacting on mathematical
  research.}

\begin{document}

\maketitle

\begin{abstract}
  In profinite groups~$G$ we consider, for any given $k \in \N$, the
  probability $Q(G,k)$ that $k$ independent random elements, uniformly
  distributed with respect to the Haar measure, generate an open
  subgroup.  In particular, we take interest in an invariant closely
  related to the lower rank, namely the probabilistic virtual rank
  \[
    \pvr(G) = \inf \{ k \in \N_0 \mid Q(G,k) =1 \}.
  \]
  Indeed, one may think of groups $G$ with finite probabilistic
  virtual rank, i.e., such that $\pvr(G) < \infty$, as being
  positively finitely generated `in a strong sense'.

  We introduce the notion of $G$ being `automorphism orbit thin' and
  show that, if $G = G_1 \times \ldots \times G_n$ is a direct product
  of finitely many hereditarily just infinite profinite groups $G_i$,
  then $\pvr(G)$ differs from $\max_{1 \le i \le n} \, \pvr(G_i)$ by
  at most one.
  
  Furthermore, we compare the probabilistic virtual rank with the
  lower rank and we show that these coincide in many cases; e.g., for
  open subgroups of powerful pro-$p$ groups and, subject to $p \ge 3$,
  for virtually nilpotent pro-$p$ groups.  Finally, we classify
  profinite groups $G$ with $\pvr(G)=1$: such groups are procyclic
  modulo a finite normal subgroup and their order, regarded as a
  Steinitz number, involves `few' primes.
\end{abstract}


\section{Introduction}

\subsection{Background}

Let $G$ be a countably based profinite group.  The \emph{lower rank}
of~$G$, denoted by
\[
  \lr(G) \in \N_0 \cup \{\infty\},
\]
is the infimum of all $r \in \N_0$ such that there is a descending
chain $H_1 \ge H_2 \ge \ldots$ of $r$-generated open subgroups
$H_i \le_\mathrm{o} G$ with trivial intersection
$\bigcap_{i \in \N} H_i = 1$.  Clearly, if $G$ has finite lower rank,
then $G$ is finitely generated.  On the other hand, the converse does
not hold: for instance, finitely generated non-abelian free profinite
groups have infinite lower rank, as can be seen from the Schreier
index formula.

Interest in the lower rank of profinite groups first appeared in
connection with the study of compact $p$-adic analytic groups; the
latter have finite (Pr\"ufer) rank and \textit{a fortiori} finite
lower rank.  Indeed, Lubotzky and Mann~\cite{LuMa87} proved that the
lower rank $\lr(G)$ of such a $p$-adic group equals the minimal number
of generators of the $\Q_p$-Lie algebra $\mathcal{L}_{\Q_p}(G)$
associated to~$G$, i.e., $\lr(G) = \mathrm{d}(\mathcal{L}_{\Q_p}(G))$.
In general, the invariant $\lr(G)$ (and when it is finite) is rather
little understood.  In particular, there is no characterisation of
profinite groups of finite lower rank, not even at a conjectural
level.  The class of profinite groups of finite lower rank is closed
under taking extensions and quotients, but is not closed under taking
subgroups.  For instance, $\SL_2(\F_p[\![t]\!])$ is known to possess
lower rank~$2$, but it contains closed subgroups of arbitrarily large
finite lower rank as well as closed subgroups that are not even
finitely generated. 

There is an interesting connection between the lower rank of a
profinite group $G$ and probabilistic generating properties.  Being
compact, the group $G$ naturally forms a probability space with
respect to its normalised Haar measure.  Here and in the following,
for $k \in \N_0$, the term `$k$ random elements $x_1, \ldots, x_k$ in
$G$' means more precisely a random element $(x_1, \ldots, x_k)$ in the
product space~$G^k$.  We take interest in the probability $Q(G,k)$
that $k$ random elements generate an \emph{open} subgroup of~$G$.  The
concept is linked to the lower rank of~$G$: it was observed in
\cite{Sh00} that $Q(G,k) = 1$ implies $\lr(G) \le k$.  Clearly, the
probabilities $Q(G,k)$, $k \in \N$, form a non-decreasing sequence
in~$[0,1]$.  A profinite group $G$ is \emph{positively finitely
  generated}, or a PFG-group for short, if and only if $Q(G,k)>0$ for
some $k \in \N$; compare with \cite[Prop.~8]{Ma96}.  In \cite{MaSh96},
Mann and Shalev showed that a profinite group is PFG if and only if it
has polynomial maximal subgroup growth; see \cite[Chap.~11]{LuSe03}
for a general overview.

We take interest in groups $G$ that are PFG `in a strong sense',
namely such that $k$ random elements almost surely generate an open
subgroup of~$G$, for some~$k$. Accordingly, we introduce the
\emph{probabilistic virtual rank} of~$G$, defined as
\[
  \pvr(G) = \inf \{k \in \N_0 \mid Q(G,k)=1 \} \in \N_0 \cup \{
  \infty\},
\]
and we start a systematic study of this invariant.  We provide some
basic examples and facts in Section~\ref{sec:basic_pvr}.  For
instance, the class of profinite groups $G$ with $\pvr(G) < \infty$ is
clearly closed under taking quotients, but it is more subtle to
identify conditions under which direct products or more generally
extensions of groups of finite probabilistic virtual rank yield again
groups with the same property.

As far as we know, the concept of `probabilistic virtual rank' has not
been singled out explicitly before, but some closely related notions
appear in the literature.  The probability $Q(G,k)$ was introduced and
studied by Mann in~\cite[p.~435]{Ma96}. Since then, only few families
of profinite groups with finite probabilistic virtual rank have been
discovered.  One of the main sources of examples comes from work of
Barnea and Larsen~\cite{BaLa04}, who showed that compact subgroups in
semisimple algebraic groups over local fields have probabilistic
virtual rank equal to two. Mann and Shalev~\cite{MaSh96} established
that every $p$-adic analytic pro-$p$ group $G$ has finite
probabilistic virtual rank and they provide an upper bound for this
invariant as a function of $\dim(G)$. In \cite[Sec.~5.3]{Sh00}, Shalev
asks for new examples of pro-$p$ groups with finite probabilistic virtual
rank.  Related investigations include~\cite{KiVa18,CoVa21}.

\subsection{Main results}

In~\cite{KlVa18}, Klopsch and Vannacci studied finite direct products
of hereditarily just infinite groups of finite lower rank. A profinite
group $G$ is said to be \emph{just infinite} if it is infinite and
each of its proper continuous quotients is finite.  The group $G$ is
\emph{hereditarily just infinite} if every open subgroup of $G$ is
just infinite.  Two profinite groups $G_1$ and $G_2$ are
\emph{commensurable} if they admit open subgroups
$U_1 \le_\mathrm{o} G_1$ and $U_2 \le_\mathrm{o} G_2$ that are
isomorphic to one another.  Our first aim is to extend the results
from~\cite{KlVa18}; a direct corollary of \cite[Prop.~3.2]{KlVa18} is
the following.

\begin{proABC}\label{prop:noncomm}
  Let $G = \prod_{i=1}^n G_i$ be a non-trivial direct product of
  finitely many pairwise non-commensurable hereditarily just infinite
  profinite groups~$G_i$.  Then the probabilistic virtual rank of $G$
  is
  \[
    \pvr(G) = \max_{1 \le i \le n} \, \pvr(G_i).
  \]
\end{proABC}
 
\begin{proof}
  Let $k = \max_{1 \le i \le n} \pvr(G_i)$.  It suffices to show that
  $\pvr(G) \le k$ and we may assume that $k < \infty$.  Let
  $x_1, \ldots, x_k$ be random elements of~$G$, and, for each
  $i \in \{1, \ldots, k\}$, write $x_i= x_{i,1} x_{i,2}\cdots x_{i,n}$
  with $x_{i,j} \in G_j$ for $1 \le j \le n$.  For every
  $j \in \{1, \ldots, n\}$, the $k$ random elements
  $x_{1,j}, \ldots, x_{k,j}$ generate almost surely an open subgroup
  $H_j \le_\mathrm{o} G_j$.  Thus
  $H = \overline{\langle x_1, \ldots, x_n \rangle} \le_\mathrm{c} G$
  is almost surely a subdirect subgroup of
  $\prod_{i=1}^n H_i \le_\mathrm{o} G$.  Since $H_1, \ldots, H_n$ are
  pairwise non-isomorphic, finitely generated and just infinite,
  \cite[Prop.~3.2]{KlVa18} implies that $H$ is almost surely open in~$G$.
\end{proof}

Our goal is a generalisation of Proposition~\ref{prop:noncomm}, in
which we remove the assumption about non-commensurability.  A first
step, based on Goursat's Lemma, is taken in Corollary~\ref{cor:2Q}.
To advance further, we need to add a technical assumption, namely that
the factors are $k$-$\Aut$-orbit thin; this concept, which involves
automorphisms of random $k$-generated subgroups and turns out to be of
independent interest, is duly introduced and investigated in
Sections~\ref{sec:proof_thm_B} and~\ref{sec:autorbthin}.  For
instance, we determine for any given finitely generated free abelian
pro-$p$ group, respectively any given finitely generated non-abelian
free pro-$p$ group~$G$, all positive integers $k$ such that $G$ is
$k$-$\Aut$-orbit thin; see Example~\ref{ex:free-ab-k-AOT} and
Proposition~\ref{prop:non-ab-free-AOT}.  Here we just remark that
every non-(virtually-abelian) hereditarily just infinite profinite
group $G$ such that $Q(G,k)=1$ is $(k+1)$-$\Aut$-orbit thin; see
Proposition~\ref{prop:Q-implies-thin} for a more general statement. As
a consequence we obtain our first main theorem.

\begin{thmABC}\label{thm:general}
  Let $G = \prod_{i=1}^n G_i$ be a direct product of finitely many
  hereditarily just infinite profinite groups~$G_i$ none of which is
  abelian-by-finite.  Then the probabilistic virtual rank of $G$
  satisfies
  \[
    \max_{1 \le i \le n} \, \pvr(G_i) \le \pvr(G) \le 1+ \max_{1 \le i
      \le n} \, \pvr(G_i) .
  \]
\end{thmABC} 

With regard to this theorem and `automorphism orbit thinness' in
general, it is natural to explore just which hereditarily just
infinite profinite groups are $k$-$\Aut$-orbit thin for suitable~$k$.
For instance, results of Ershov~\cite{Er10} and Klopsch~\cite{Kl00}
imply that the Nottingham group
$\mathcal{N}_q = \Aut^1(\F_q(\!(t)\!)\;\!\!)$ is $2$-$\Aut$-orbit thin for
finite fields $\F_q$ of characteristic at least~$5$; see
Proposition~\ref{prop:Nott-2-aut-orb-thin}.  We recall that it is a
long-standing open problem whether $\mathcal{N}_q$ has probabilistic
virtual rank $\pvr(\mathcal{N}_q)=2$; compare with
\cite[Probl.~20]{Sh00}.

Hereditarily just infinite profinite groups arising from split simple
algebraic groups are arguably the best-understood examples of
hereditarily just infinite profinite groups that are not
abelian-by-finite.  In the present article we verify that such groups
are $2$-$\Aut$-orbit thin.  In this way we cover, in particular,
relevant examples within the classes of $p$-adic analytic and
$\F_p[\![t]\!]$-analytic pro-$p$ groups, such as the principal congruence subgroups $\SL_2^1(\Z_p)$ and
$\SL_2^1(\F_p[\![t]\!])$.

\begin{thmABC}\label{thm:autorbthin}
  Let $G$ be a compact open subgroup of $\mathsf{G}(F)$ with
  $G \cap \mathrm{Z}(\mathsf{G}(F)) = 1$, where $\mathsf{G}$ is a
  split simply connected absolutely simple algebraic group over a
  non-archimedean local field~$F$.  Then $G$ is a $2$-$\Aut$-orbit
  thin hereditarily just infinite profinite group.
\end{thmABC}

Combining Theorems~\ref{thm:general} and \ref{thm:autorbthin}, we
recover special cases of a result of Barnea and
Larsen~\cite[Thm.~3.1]{BaLa04} for direct products of simple algebraic
groups.  Other examples of hereditarily just infinite profinite groups
can be constructed as infinitely iterated wreath products in product
action and as pro-$p$ groups with positive weighted deficiency; see
\cite{Va16,KlVa17} and~\cite{ErJa13}.  We do not know if any of these
groups are $k$-$\Aut$-orbit thin, for suitable~$k$, because the
automorphisms of their random subgroups are little understood.  It
would be of independent interest to develop a framework for handling
such automorphisms.

\smallskip

In the remaining part of the article we concentrate on the study of
probabilistic virtual rank in comparison to the lower rank and within
particular classes of profinite groups.  It was observed in
\cite[Sec.~5.3]{Sh00} that every profinite group $G$ satisfies
\begin{equation}\label{eq:lr_pvr}
  \lr(G) \le \pvr(G).
\end{equation}
A characterisation of profinite groups $G$ for which equality, i.e.,
$\lr(G) = \pvr(G)$, holds is an interesting, albeit challenging task,
even within the class of pro-$p$ groups or $p$-adic analytic pro-$p$
groups, say.  We recall that every compact $p$-adic analytic group
contains an open pro-$p$ subgroup that is powerful, i.e., an open
pro-$p$ subgroup $P$ such that $[P,P] \subseteq P^p$ for $p \ge 3$ or
$[P,P] \subseteq P^4$ for $p=2$.  Our next result shows that lower
rank and probabilistic virtual rank coincide for open subgroups of
powerful pro-$p$ groups and, if $p$ is odd, also for virtually
nilpotent pro-$p$ groups.

\begin{thmABC}\label{thm:uniform_lr_pvr}
  Let $G$ be a finitely generated pro-$p$ group, for a prime~$p$.

  \noindent \textup{(1)} If $G \le_\mathrm{o} P$ is an open subgroup
  of a powerful pro-$p$ group~$P$, then
  \[
    \pvr(G) = \lr(G) = \mathrm{d}(\mathcal{L}_{\Q_p}(G)).
  \]

  \noindent \textup{(2)} If $G$ is virtually nilpotent and $p \ge 3$, then
  \[
    \pvr(G) = \lr(G) = \mathrm{d}(\mathcal{L}_{\Q_p}(G)) =
    \dim (\mathcal{L}_{\Q_p}(G) /
    [\mathcal{L}_{\Q_p}(G), \mathcal{L}_{\Q_p}(G)]).
  \]
\end{thmABC}

It is natural to ask to what extent the conclusion $\pvr(G) = \lr(G)$
holds or fails for more general compact $p$-adic analytic groups~$G$;
compare with Examples~\ref{ex:virt_cycl} and~\ref{ex:virt-GL2}.  It is
an open question whether $\pvr(G) - \lr(G)$ be bounded for $p$-adic
analytic pro-$p$ groups; see
Question~\ref{que:uniform-bound-pvr-lr}. Another open problem is
whether there exist pro-$p$ groups $G$ such that $\lr(G)<\infty$ and
$\pvr(G)=\infty$; see \cite[Probl.~22]{Sh00}.  Examples of
\emph{profinite} groups with this property are known; see
\cite[Sec.~5]{KL}.  We produce examples of semisimple profinite groups
$G$ such that $\pvr(G) - \lr(G)$ is finite, but arbitrarily large; see
Proposition~\ref{pro:pvr-lr-arbitrarly-large}.

Finally, we characterise profinite groups of probabilistic virtual
rank one as follows. As customary, for a profinite group $G$ we denote
by $\pi(G)$ the set of primes dividing the order of $G$, regarded as a
Steinitz number.

\begin{thmABC}\label{thm:pvr=1}
  Let $G$ be an infinite profinite group.  Then $G$ has $\pvr(G)=1$ if
  and only if there exists a finite normal subgroup
  $N \trianglelefteq_\mathrm{c} G$ such that $G/N$ is procyclic and
  \[
    \sum\limits_{p\in \pi(G)} p^{-1} <\infty.
  \]
\end{thmABC}

We remark that the arithmetic condition in Theorem~\ref{thm:pvr=1}
rules out groups such as the procyclic group~$\widehat{\Z}$, which has
probabilistic virtual rank two.  Slightly more general, we consider
virtually abelian profinite groups and we obtain necessary conditions
for lower rank and probabilistic virtual rank to coincide; see
Corollary~\ref{cor:virt-ab-lr-equals-pvr}.  Natural extensions of
Theorem~\ref{thm:pvr=1}, a characterisation of profinite groups $G$
with $\pvr(G)=2$, say, appear to be elusive.  As mentioned above, open
compact subgroups in semisimple algebraic groups over local fields
have probabilistic virtual rank two.  This indicates that the
structural complexity of $G$ increases rapidly with $\pvr(G)$.

\medskip

\noindent \textit{Notation and Conventions.} For primes~$p$, we write
$\F_p$, $\Z_p$, $\Q_p$ to denote the prime field of
characteristic~$p$, the ring of $p$-adic integers and the field of
$p$-adic numbers, respectively.  For $m \in \N \cup \{\infty\}$, we
write $C_m$ to denote a cyclic group of order~$m$.  Functions are
typically written from the right.  Thus, for $f \colon A \to B$ and
$x\in A$, we denote by $x^f$ the image of $x$ and we write $S f$ for
the image of a subset $S \subseteq A$.

In the context of topological groups, we use tacitly the terms
`subgroup' and `homomorphism' for `closed subgroup' and `continuous
homomorphism'.  In particular, the `subgroup' generated by a set $X$
always refers to the closed subgroup generated by~$X$.  We write
$X \subseteq_\mathrm{o} G$ and $H \le_\mathrm{o} G$ to emphasise that
a subset or a subgroup of a topological group $G$ is open.  Similarly,
we write $X \subseteq_\mathrm{c} G$ and $H \le_\mathrm{c} G$ to
emphasise that the subset or subgroup is closed in~$G$.  The minimal
number of generators $\mathrm{d}(G)$ refers to topological generators
of~$G$.

A subdirect subgroup $H$ of a finite direct product
$G = \prod_{i=1}^n G_i$ of groups is a subgroup which projects onto
each (displayed) factor~$G_i$; and it is common practice to say, $H$
is a subdirect product of $G_1, \ldots, G_n$.

For a group $G$ acting on a set $X$ (from the right), $H \le G$ and
$x\in X$, we denote by $x . H$ the $H$-orbit of~$x$.  For
$Y\subseteq X$, we denote by $\St_G(Y)$ the pointwise stabiliser of
$Y$ in~$G$.  If $Y = \{ y_1, \ldots, y_r \}$ is finite, we write
$\St_G(y_1,\ldots,y_r) = \St_G(\{y_1,\ldots,y_r\})$ to simplify the
notation.  In particular, the notation is employed for the natural
action of $\Aut(G)$ or a subgroup thereof on~$G$, without special
mention.

For primes~$p$, we use `uniform pro-$p$ group' as short for
`uniformly powerful pro-$p$ group'.  For a uniform pro-$p$ group $U$
we write $L(U)$ for the $\Z_p$-Lie lattice associated to $U$;
compare with~\cite[Chap.~7]{DDMS}.  If $G$ is a $p$-adic analytic
group with uniform open pro-$p$ subgroup~$U$, then
$\mathcal{L}_{\Q_p}(G) = \Q_p \otimes_{\Z_p}
L(U)$ is the $\Q_p$-Lie algebra associated to $G$.

Other possibly non-familiar notation is defined at its first
occurrence.

\medskip

\noindent \textit{Organization.} In Section~\ref{sec:basic_pvr} we
establish several basic auxiliary results about the probabilistic
virtual rank $\pvr(G)$ of general profinite groups~$G$.  In
Section~\ref{sec:red_step} the proof of Theorem~\ref{thm:general} is
reduced to the case $n=2$; in Section~\ref{sec:proof_thm_B}, we settle
this case using the notion of automorphism orbit thinness.  In
Section~\ref{sec:autorbthin} we develop a sufficient criterion for
this kind of thinness and apply it to the Nottingham group over a
finite field of characteristic at least~$5$.  In
Section~\ref{sec:lietype} we derive Theorem~\ref{thm:autorbthin} about
split simple algebraic groups over local fields.  In
Section~\ref{sec:lr_pvr} we prove the first part of
Theorem~\ref{thm:uniform_lr_pvr}, about open subgroups of powerful
pro-$p$ groups.  The second part of Theorem~\ref{thm:uniform_lr_pvr},
about virtually nilpotent pro-$p$ groups, and Theorem~\ref{thm:pvr=1},
which characterises profinite groups $G$ with $\pvr(G)=1$, are
established in Section~\ref{sec:small_PVR}.  Finally, in
Section~\ref{sec:gaps}, we construct semisimple profinite groups $G$
with finite, but arbitrarily large gap between $\pvr(G)$ and $\lr(G)$.

\subsection*{Acknowledgments}
The second author is funded by the Italian program Rita Levi
Montalcini for young researchers, Edition 2021. Most of the contribution from the third author was given during his doctorate program at Università degli Studi di Milano-Bicocca and, in particular, while visiting the other authors at HHU D\"usseldorf. The authors thank
Benoit Loisel for kindly suggesting arguments that are used in
Section~\ref{sec:lietype} to handle normalisers of compact open
subgroups in semisimple groups over local fields.


\section{Basics on the probabilistic virtual
  rank}\label{sec:basic_pvr}

Let $G$ be a profinite group and let $\mu_G$ denote the normalised
Haar measure so that $\mu_G(G) = 1$.  When there is little risk of
confusion, we drop the subscript and simply write~$\mu$ for $\mu_G$.
For $k\in \N$ we denote by
\[
  Q(G,k) = \mu_{G^k}\left( \left\{ (x_1,\ldots,x_k)\in G^k \mid
      \langle x_1, \ldots, x_k \rangle \le_{\mathrm{o}} G \right\}
  \right)
\]
the probability that $k$ random elements in $G$ generate an open
subgroup.

\begin{ex}
  It is shown in~\cite{Lu93}, that $Q(G,k)=0$ for every $k \in \N$, if
  $G$ is a non-abelian free profinite group.  In contrast,
  $Q(G,k) > 0$ for every $k \in \N$ with $k \ge \mathrm{d}(G)$, if $G$
  is a pro-$p$ group; this is because $X \subseteq G$ generates $G$ if
  and only if $X$ generates $G$ modulo the Frattini subgroup
  $\Phi(G) \trianglelefteq_\mathrm{o} G$.
\end{ex}

From the introduction, we recall that the probabilistic virtual rank
of $G$ is defined as
\[
  \pvr(G) = \inf \{k \in \N_0 \mid Q(G,k)=1 \} \in \N_0 \cup \{
  \infty\}.
\]
We collect some basic properties of $\pvr(G)$.  Clearly, $\pvr(G) = 0$
if and only if $G$ is finite.  Also the first lemma is self-evident.

\begin{lem}\label{lem:quotient}
  Let $G$ be a profinite group and $N \trianglelefteq_\mathrm{c}
  G$. Then, $\pvr(G/N) \le \pvr(G)$.
\end{lem}

The next two lemmata provide control over $\pvr(G)$ in situations
where $G$ is a direct product of groups of mutually coprime order or
where we want to pass to a quotient $G/N$ by a finite normal subgroup
$N \trianglelefteq_\mathrm{c} G$.  Lemma~\ref{lem:dirprod} can be
proved directly or regarded as a consequence of Goursat's lemma;
compare with Lemma~\ref{lem:goursat}.

\begin{lem}\label{lem:dirprod}
  Let $G = G_1 \times G_2$ be the direct product of profinite groups
  $G_1, G_2$ such that
  $\gcd(\lvert G_1 \rvert, \lvert G_2 \rvert) = 1$.  If
  $Q(G_1,k_1) = Q(G_2,k_2) = 1$ for some $k_1, k_2 \in \N$, then
  $Q(G,k) = 1$ for $k = \max\{k_1,k_2\}$.  In particular, $G$
  satisfies $\pvr(G) = \max \{ \pvr(G_1), \pvr(G_2) \}$.
\end{lem}

Currently, we do not know if, more generally, the class of profinite
groups $G$ with $\pvr(G) < \infty$ is closed under taking finite
direct products.

\begin{lem}\label{lem:fin_norm}
  Let $G$ be a profinite group and let
  $N \trianglelefteq_\mathrm{c} G$ be a finite normal subgroup. Then
  $G$ satisfies $\pvr(G)=\pvr(G/N)$.
\end{lem}

\begin{proof}
  Lemma~\ref{lem:quotient} implies $\pvr(G/N) \le \pvr(G)$.  Next
  suppose that $k = \pvr(G/N) < \infty$ and consider
  $H = \langle x_1, \ldots, x_k \rangle \le_\mathrm{c} G$ for random
  elements $x_1, \ldots, x_k \in G^k$.  Almost surely,
  $x_1, \ldots, x_k$ generate an open subgroup of $G$ modulo~$N$,
  hence the finite union $\bigcup_{n\in N} H n = H N$ is open in~$G$,
  hence $\mu_G(H) > 0$ and $H \le_\mathrm{o} G$.  This gives
  $Q(G,k) = Q(G/N,k) = 1$ and thus $\pvr(G) \le k = \pvr(G/N)$.
\end{proof}

Next we prove that the probabilistic virtual rank being finite is a
commensurability invariant, even though its exact value is not, as
basic examples such as $\Z_p$ versus $\Z_p \rtimes C_2$ show; compare
with Theorem~\ref{thm:pvr=1} and Example~\ref{ex:virt_cycl}.

\begin{lem} \label{lem:opensub}
  Let $G$ be a profinite group and let $H \le_\mathrm{o} G$.  Then
  $\pvr(H)$ is finite if and only if $\pvr(G)$ is finite; indeed,
  \[
    \pvr(H) \le \pvr(G) \le 1 + \lvert G:H \rvert \pvr(H).
  \]  
\end{lem}

\begin{proof}
  It was proved in \cite[Prop.~9]{Ma96} that $\pvr(H)\le \pvr(G)$.
  Thus it suffices to show that $k = \pvr(H) < \infty$ implies
  $\pvr(G) < m$ for $m = 1 + \lvert G : H \rvert \, k$.  Indeed, among
  any selection of $m$ random elements $x_1, \ldots, x_m$ in~$G$, we
  surely find $k+1$ of them, $y_0, \ldots, y_k$ say, belonging to the
  same (left-)coset of $H$ in~$G$.  Thus
  $\langle x_1, \ldots, x_m \rangle$ surely contains $k$ random
  elements $y_0^{-1} y_1, \ldots, y_0^{-1} y_k$ of $H$ which almost
  surely generate an open subgroup of~$H$.  \textit{A fortiori}
  $x_1, \ldots, x_m$ almost surely generate an open subgroup of~$G$,
  and we conclude that $\pvr(G) \le m <\infty$.
 \end{proof}

 In passing, we mention that also the property of having finite lower
 rank is inherited by open subgroups and by quotients.  Here we show
 that, in contrast to the probabilistic virtual rank, we can even
 control rather easily the lower rank of extensions of groups of
 finite lower rank.
 
\begin{prop}
  Let $G$ be a profinite group and let
  $N \trianglelefteq_\mathrm{c} G$.  Then $G$ satisfies
  \[
    \lr(G) \le \lr(G/N) + \lr(N).
  \]
\end{prop}

\begin{proof}
  Suppose that $m= \lr(G/N)$ and $n = \lr(N)$ are finite, and let
  $H \le_\mathrm{o} G$.  We produce $L \le_\mathrm{o} G$ such that
  $L \subseteq H$ and $\mathrm{d}(L)\le m+n$, as follows.

  Since $HN/N$ is open in $G/N$, there are $x_1, \ldots, x_m \in G$
  such that $\langle x_1,\ldots, x_m\rangle N \le_\mathrm{o} G$ and
  $\langle x_1,\ldots, x_m\rangle N \subseteq HN$.  Since $H \cap N$
  is open in~$N$, there are $y_1, \ldots, y_n$ such that
  $\langle y_1,\ldots, y_n\rangle \le_\mathrm{o} N$ and
  $\langle y_1,\ldots, y_n\rangle \subseteq H\cap N$.  Hence
  $L= \langle x_1,\ldots, x_m,y_1,\ldots, y_n\rangle$ is open in $G$
  and contained in~$H$.
\end{proof}


\section{Reduction step for the proof of
  Theorem~\ref{thm:general}}\label{sec:red_step}
Theorem~\ref{thm:general} is to provide an upper bound for the
probabilistic virtual rank of certain finite direct products of
profinite groups.  In this section we show that, if the assertion in
the theorem holds for direct products of two groups, then it holds for
direct products of any finite length.  One of the ingredients is a
profinite version of Goursat's lemma, which can be established just as
for discrete groups; see~\cite[Thm.~5.5.1]{Ha59}.

\begin{lem}[Goursat's lemma] \label{lem:goursat} Let $V$ be a
  subdirect subgroup of a profinite group $G=G_1 \times G_2$.  Then
  $N_1 = V \cap G_1 \trianglelefteq_\mathrm{c} G$,
  $N_2 = V \cap G_2 \trianglelefteq_\mathrm{c} G$ and there exists an
  isomorphism $\varphi \colon G_1/N_1\to G_2/N_2$ such that the group
  $V/(N_1 N_2)$ is mapped isomorphically to
  \[
    \big\{ \big( g N_1, (gN_1) \varphi \big) \mid g\in G_1 \big\}
    \le_\mathrm{c} \nicefrac{\displaystyle G_1}{\displaystyle
      \raisebox{-4pt}{$N_1$}} \times \nicefrac{\displaystyle
      G_2}{\displaystyle \raisebox{-4pt}{$N_2$}}
  \]
  under the canonical isomorphism $(G_1 \times G_2)/(N_1 \times N_2)
  \overset{\cong}{\to} (G_1/N_1) \times (G_2/N_2)$.
\end{lem}


In the following we consider profinite groups $G$ which admit a direct
product decomposition $G = \prod_{i=1}^n G_i$, where $n \in \N$ and
$G_1, \ldots, G_n \trianglelefteq_\mathrm{c} G$.  For
$I\subseteq \{1,\ldots,n\}$, we consider the canonical projection
$\pi_I \colon \prod_{i=1}^n G_i \to \prod_{i\in I} G_i \le_\mathrm{c}
G$, and we use $\pi^{\mathsf{c}}_I$ as shorthand for the
`complementary' projection $\pi_{\{1,\ldots,n\} \smallsetminus I}$.
If $I = \{i\}$ is a singleton, we write $\pi_i, \pi^{\mathsf{c}}_i$
rather than $\pi_{\{i\}}, \pi^{\mathsf{c}}_{\{i\}}$.  We denote by
$\boldsymbol{\pi}$ the family of all projections $\pi_I$,
$I \subseteq \{1,\ldots,n\}$.

\begin{lem}\label{lem:subnormgroups}
  Let $G=\prod_{i=1}^n G_i $, with projections $\boldsymbol{\pi}$, be
  a finite direct product of hereditarily just infinite profinite
  groups $G_i$ none of which is abelian-by-finite.  Suppose that
  $V \le_\mathrm{o} G$ and $N \trianglelefteq_\mathrm{c} V$.  Then $N$
  satisfies either $N \pi_i = 1$ for at least one
  $i\in\{1,\ldots, n\}$ or $N \le_\mathrm{o} G$.
\end{lem}

\begin{proof}
  Suppose that $N\pi_i \neq 1$ for all $i \in \{1,\ldots,n\}$.  For
  each $i \in \{1,\ldots,n\}$, the group $N \pi_i$ is normal in
  $V\pi_i \le_\mathrm{o} G_i$ and, since $V\pi_i$ is just infinite, we
  deduce that $N\pi_i \le_\mathrm{o} G_i$.  Thus
  $\widetilde{G} = \prod_{i=1}^n N\pi_i \le_\mathrm{o} G$, and it
  suffices to show that $N \le_\mathrm{o} \widetilde{G}$.  Replacing
  $G$ by $\widetilde{G}$ and $V$ by $\widetilde{G} \cap V$, we may assume that $N\pi_i = G_i$ for all
  $i \in \{1,\ldots, n\}$; that is, $N$ is a subdirect product of
  $G=\prod_{i=1}^n G_i $.
	
  We use induction on~$n$ to show that $N \le_\mathrm{o} G$.  The base
  case $n=1$ is trivial, and we assume that $n \ge 2$.  By induction,
  $N \pi^{\mathsf{c}}_1$ is open in
  $G \pi^{\mathsf{c}}_1 = \prod_{i=2}^n G_i$.
  Lemma~\ref{lem:goursat}, applied to $N$ regarded as a subdirect
  subgroup of $W = G_1 \times N \pi^{\mathsf{c}}_1$, yields
  $N_1 = N \cap G_1 \trianglelefteq_\mathrm{c} W$,
  $M = N \cap N \pi^{\mathsf{c}}_1 \trianglelefteq_\mathrm{c} W$ and
  an isomorphism $ G_1/N_1 \cong N \pi^{\mathsf{c}}_1 /M$.  This
  implies: if $N_1$ is open in $G_1$, then $M$ is open in
  $N \pi^{\mathsf{c}}_1$, and thus $N$ is open
  in~$W \le_\mathrm{o} G$.
	
  Now suppose, for a contradiction, that $N_1$ is not open in $G_1$.
  Set $V_1 = G_1 \cap V$ so that
  $N_1 \trianglelefteq_\mathrm{c} V_1 \le_\mathrm{o} G_1$.  Since
  $G_1$ is hereditarily just infinite, we conclude that $N_1 = 1$.
  Lemma~\ref{lem:goursat} yields a surjective homomorphism
  $\vartheta \colon N \pi^{\mathsf{c}}_1 \to G_1$ with kernel $M$ such
  that
  \[
    N = \{ a^\vartheta a \mid a \in N \pi^{\mathsf{c}}_1 \} \cong N
    \pi^{\mathsf{c}}_1.
  \]
  In other words, $\pi^{\mathsf{c}}_1$ induces an isomorphism from $N$
  onto $N \pi^{\mathsf{c}}_1$, with inverse $a \mapsto a^\vartheta a$.
  For every $g \in G_1$ there is an element
  $a \in N \pi^{\mathsf{c}}_1$ such that $g = a^\vartheta$, and hence
  for all $h \in V_1$ we conclude from
  \[
    a^\vartheta a \in N \quad \text{and} \quad (a^\vartheta)^h a =
    (a^\vartheta a)^h \in N
  \]
  that $g = a^\vartheta = (a^\vartheta)^h = g^h$.  Hence
  $V_1 \le _\mathrm{o} G_1$ is central in $G_1$, in contradiction to
  the fact that $G_1$ is not abelian-by-finite.
\end{proof}

The next proposition identifies situations in which redundant factors
can be `weeded out' from direct products of hereditarily just infinite
profinite groups.

\begin{prop}\label{prop:subdirect_product}
  Let $G=\prod_{i=1}^n G_i $, with projections $\boldsymbol{\pi}$, be
  a finite direct product of hereditarily just infinite profinite
  groups $G_i$ none of which is abelian-by-finite, and let $V$ be a
  closed subgroup of~$G$ such that $V\pi_i \le_\mathrm{o} G_i$ for
  $1 \le i \le n$.  Let $J$ be a set of representatives for the
  equivalence classes of the equivalence relation $\sim_V$ on
  $\{1,\ldots,n\}$ defined as follows:
  \begin{align*}
    i \sim_V j %
    & \quad \text{if and only if} &&  \text{either $i=j$ or there exists an
                                isomorphism} \\
    &&& \text{$\varphi \colon V \pi_i \to V \pi_j$ such that
    $V \pi_{\{i,j\}} = \{ g g^\varphi \mid g \in V \pi_i \}$.}
  \end{align*}
  Then $\pi_J$ maps $V$ isomorphically to an open subgroup of
  $\prod_{i\in J} G_i$.
\end{prop}

\begin{proof}
  Clearly, $\pi_J$ maps $V$ isomorphically to a closed subgroup of
  $\prod_{i\in J}G_i$. Hence, we may assume that $J = \{1,\ldots, n\}$
  and it suffices to show that $V$ is open in $G$.
	
  We proceed by induction on~$n$. The base case $n=1$ is trivial, and
  we assume that $n\geq 2$.  Lemma~\ref{lem:goursat}, applied to
  $W = V \pi_1 \times V \pi^{\mathsf{c}}_1$, yields
  $N_1 = V \cap G_1 \trianglelefteq_\mathrm{c} W$ and
  $M_1 = V \cap G \pi^{\mathsf{c}}_1 \trianglelefteq_\mathrm{c} W$
  satisfying $N_1 \times M_1 = N_1M_1\trianglelefteq_\mathrm{c} V$ as
  well as an isomorphism
  $\varphi \colon V\pi_1 / N_1\to V \pi^{\mathsf{c}}_1 / M_1$ such
  that
  \[
    \nicefrac{\displaystyle V}{\displaystyle \raisebox{-4pt}{$N_1 M_1$}} \cong
    \{(aN_1,(aN_1)\varphi) \mid a \in V\pi_1 \}.
  \]
  The isomorphism $\varphi$ lifts to a surjective homomorphism
  $\widetilde{\varphi} \colon V\pi_1 \to V\pi^{\mathsf{c}}_1/M_1$.  By
  induction, $V\pi^{\mathsf{c}}_1$ is open in $G \pi^{\mathsf{c}}_1$.
  If $M_1 \le_\mathrm{o} V \pi^{\mathsf{c}}_1$, then
  $V\pi_1 / N_1 \cong V \pi^{\mathsf{c}}_1/ M_1$ implies that $N_1$ is
  open in $V\pi_1$.  Consequently $V$ is open in $G$.

  Now suppose, for a contradiction, that $M_1$ is not open in
  $V\pi^{\mathsf{c}}_1$.  Lemma~\ref{lem:subnormgroups} yields,
  without loss of generality, $M_1 \pi_2 = 1$.  Thus
  $\pi_2 \vert_{V \pi^{\mathsf{c}}_1}$ induces a surjective
  homomorphism
  $\widetilde{\pi}_2 \colon V\pi^{\mathsf{c}}_1 /M_1 \to V\pi_2$.  We
  obtain a surjective homomorphism
  $\iota = \widetilde{\varphi} \, \widetilde{\pi}_2\colon V\pi_1 \to
  V\pi_2$.  Since $V\pi_1$ is just infinite, $\iota$ is, in fact, an
  isomorphism.  Moreover, our construction yields
  $V \pi_{\{1,2\}} = \{ a a^\iota \mid a \in V\pi_1 \}$ and
  $1\sim_V 2$, a contradiction.
\end{proof}

\begin{cor}\label{cor:2Q}
  Let $n \in \N$ with $n \ge 2$, and let $G = \prod_{i=1}^n G_i$ be a
  direct product of hereditarily just infinite profinite groups $G_i$
  none of which is abelian-by-finite.  Then $G$ satisfies
  \[
    \pvr(G) = \max _{1 \leq i < j \leq n} \pvr(G_i \times G_j).
  \]
\end{cor}
  
\begin{proof}
  For short we set
  \[
    k = \max_{1 \leq i < j \leq n} \pvr(G_i \times G_j).
  \]
  It suffices to prove that $\pvr(G) \le k$, and we may assume that
  $k < \infty$.  Let $x_1, \ldots, x_k$ be random elements of~$G$,
  and, for each $i \in \{1, \ldots, k\}$, write
  $x_i= x_{i,1} x_{i,2}\cdots x_{i,n}$ with $x_{i,j} \in G_j$ for
  $1 \le j \le n$.  Let $V=\langle x_1,\ldots, x_k \rangle$.  As
  before denote by $\boldsymbol{\pi}$ the projections associated with
  the decomposition $G = \prod_{i=1}^n G_i$.  For $1 \le i < j \le n$,
  the subgroup $V \pi_{\{i,j\}}$ is almost surely open in
  $G_i\times G_j$.  Consequently, the $\sim_V$-equivalence classes
  defined in Proposition~\ref{prop:subdirect_product} are almost
  surely singletons, and the proposition shows that $V$ is almost
  surely open in~$G$.
\end{proof}


\section{Automorphism orbit thinness and the proof of
  Theorem~\ref{thm:general}}\label{sec:proof_thm_B}

Our aim is to control the probability of generating open subgroups in
direct products of hereditarily just infinite profinite groups.  It
will become clear that for this purpose it is important to understand
the structure of the automorphism groups of the factors.
Unfortunately, our current knowledge of the automorphism groups of
hereditarily just infinite groups is too limited to progress in
full generality.

As a remedy, we introduce a condition to ensure that the automorphism
groups of such groups are well-behaved for our purposes.  The
resulting notion of `automorphism orbit thinness' appears to be of
independent interest for infinite profinite groups that are positively
finitely generated, as we discuss shortly.

\begin{defn}
  Let $G$ be a profinite group and let $k \in \N$.  We say that $G$ is
  \emph{$k$-$\Aut$-orbit thin} if the following holds: for every
  random $k$-tuple $(x_1, \ldots, x_k)$ of elements from $G$ and
  $V = \langle x_1,\ldots,x_k\rangle \le_\mathrm{c} G$ we almost
  surely have
  \begin{equation} \label{equ:def-k-aut-orb-thin} \mu_G \left( x_1
      . \St_{\Aut(V)}(x_2, \ldots, x_k) \right) = 0.
  \end{equation}
\end{defn}

\begin{rmk-no-number}  
  We observe that, if $Q(G,k)=1$, then
  $V = \langle x_1,\ldots,x_k\rangle$ is almost surely open in $G$ and
  $\mu_G$ could be replaced by $\mu_V$ in
  \eqref{equ:def-k-aut-orb-thin} to arrive at the same concept of
  $k$-$\Aut$-orbit thinness.
\end{rmk-no-number}

Clearly, for a profinite group $G$ to be $k$-$\Aut$-orbit thin, for
some $k \in \N$, it is necessary that $G$ is infinite.  For similarly
trivial reasons, the group $G$ is $k$-$\Aut$-orbit thin for all
$k \in \N$ such that $Q(G,k)=0$.  We recall that a profinite group $G$
is positively finitely generated (PFG) if and only if $Q(G,k)>0$ for
some $k \in \N$.  An example of a finitely generated, but non-PFG
group is the free profinite group on $d\ge 2$ generators; accordingly,
non-abelian free profinite groups are $k$-$\Aut$-orbit thin for all
$k \in \N$.  Our interest is in PFG-groups $G$ that are
$k$-$\Aut$-orbit thin for $Q(G,k)>0$ and, more specifically, in groups
$G$ that are $k$-$\Aut$-orbit thin for $k = \pvr(G) < \infty$; see
Proposition~\ref{prop:2cases} below.

\smallskip

Next we discuss basic examples related to the notion of being
$k$-$\Aut$-orbit thin.  Clearly, every finitely generated virtually
pro-$p$ group $G$ is PFG with $Q(G,\mathrm{d}(G))>0$.

\begin{ex}
  \label{ex:free-ab-k-AOT}
  Let $p$ be a prime, and let $d,k \in \N$.  We claim that the free
  abelian pro-$p$ group $G = \Z_p^{\, d}$ is $k$-$\Aut$-orbit
  thin if and only if $k \ne d$.

  \smallskip

  For $k<d$, there are no open subgroups of $G = \Z_p^{\, d}$ that are
  $k$-generated; hence $G$ is trivially $k$-$\Aut$-orbit thin.  Next
  we consider the case $k=d$.  We claim that
  \begin{equation} \label{equ:gen-open-alm-surely} Q(\Z_p^{\, d},d)
    =1.
  \end{equation}
  Indeed, $d$ random elements $y_1, \ldots, y_d$ of $\Z_p^{\, d}$
  written in coordinates can be taken as rows to form a corresponding
  random matrix $M(y_1,\ldots,y_d) \in \mathrm{Mat}_d(\Z_p)$.  We
  observe that $y_1, \ldots, y_d$ generate an open subgroup of
  $\Z_p^{\, d}$ if and only if the matrix $M(y_1,\ldots,y_r)$ lies in
  $\mathrm{Mat}_d(\Z_p) \cap \GL_d(\Q_p)$.  This implies that
  $y_1,\ldots,y_d$ almost surely generate an open subgroup of
  $\Z_p^{\, d}$; compare with the proof of
  Theorem~\ref{thm:uniform_lr_pvr}, part (1) in
  Section~\ref{sec:lr_pvr} below, where the same argument is used in a
  somewhat more general situation.

  Thus, almost surely, random elements $x_1,\ldots,x_d$ of
  $G= \Z_p^{\, d}$ generate an open subgroup $V$ of $G$ and
  $V \cong \Z_p^{\, d}$.  In this situation
  $\mathrm{Aut}(V)\cong \GL_d(\Z_p)$ and, with respect to a suitable
  choice of basis, the stabiliser
  $\mathrm{St}_{\mathrm{Aut}(V)}(x_2,\ldots,x_d)$ corresponds to the
  subgroup of all matrices whose first row yields a vector in
  $(\Z_p^{\, \times}) \times \Z_p^{\, d-1}$ and whose remaining rows
  are equal to the corresponding rows of the identity matrix.  Hence
  the orbit $x_1.\mathrm{St}_{\mathrm{Aut}(V)}(x_2,\ldots,x_d)$
  corresponds to
  $(\Z_p^{\, \times})\times \Z_p^{\, d-1} \subseteq \Z_p^{\, d}$, a
  subset of measure $1 - p^{-1} \ne 0$.  This shows that
  $G = \Z_p^{\, d}$ is \emph{not} $d$-$\Aut$-thin.

  Finally, we consider the case $k > d$.  Let $x_1, \ldots, x_k$ be
  $k$ random elements of~$G$.  Almost surely, both subgroups
  $W = \langle x_2, \ldots, x_k \rangle$ and
  $V = \langle x_1, \ldots, x_k \rangle$ are open in~$G$, and we can
  use the natural embedding of $V$ into the $\Q_p$-vector space
  $\mathcal{V} = \Q_p \otimes_{\Z_p} G \cong \Q_p^{\, d}$ to regard
  $\mathrm{Aut}(V)$ as a compact open subgroup of
  $\GL(\mathcal{V}) \cong \GL_d(\Q_p)$.  In
  this situation
  $\mathrm{St}_{\mathrm{Aut}(V)}(x_2, \ldots, x_k)$ stabilises
  elementwise the open subgroup $W \le_\mathrm{o} V$, hence its
  $\Q_p$-span $\Q_p W = \mathcal{V}$.  This shows that
  $\mathrm{St}_{\mathrm{Aut}(V)}(x_2, \ldots, x_k) = \{
  \mathrm{id}_\mathcal{V} \}$ and consequently the orbit
  $x_1.\mathrm{St}_{\mathrm{Aut}(V)}(x_2,\ldots,x_k)$ has measure
  zero.  The group $G$ is $k$-$\Aut$-orbit thin as claimed.
\end{ex}

\begin{ex} \label{ex:virt-procyc-AOT} Let $p$ be a prime, and let
  $m \in \N$ be such that $m \ge 2$ and $\Z_p$ contains a primitive
  $m$th root of unity, $\zeta$ say.  The latter condition is
  equivalent to $m=2$ for $p=2$, and $m \mid (p-1)$ for $p \ge 3$.  We
  consider the $p$-adic analytic group
  $G = \langle z \rangle \ltimes A \cong C_m \ltimes \Z_p$, where $z$
  acts on $A \cong \Z_p$ by way of multiplication by~$\zeta$.  We
  claim that $G$ is not $k$-$\Aut$-orbit thin for any $k \in \N$.

  \smallskip

  First suppose that $k = 1$.  With probability $m^{-1}(1-p^{-1}) > 0$
  a random element $x_1$ in $G$ satisfies
  $V = \langle x_1 \rangle = A$.  We observe that in this situation
  $\mathrm{St}_{\mathrm{Aut}(V)}(\varnothing) = \Aut(V) \cong
  \GL_1(\Z_p)$ and hence
  \[
    \mu_G \bigl( x_1 . \mathrm{St}_{\mathrm{Aut}(V)}(\varnothing)
    \bigr) = \mu_G \bigl( \{ a \in A \mid \langle a \rangle = A\}
    \bigr) = m^{-1} (1 - p^{-1}) > 0.
  \]
  This shows that $G$ is not $1$-$\Aut$-orbit thin.

  Now suppose that $k \ge 2$ and consider $k$ random elements
  $x_1, \ldots, x_k \in G$.  With probability $m^{-k} (1-p^{-1}) > 0$,
  we have $x_1 \in zA$, $\langle x_2 \rangle = A$ and
  $x_3, \ldots, x_k \in A$.  In this situation, we see that
  $V = \langle x_1, \ldots, x_k \rangle = G$ and, for every $b \in A$,
  the automorphism $\psi_b \in \mathrm{Aut}(G)$ determined by
  $z \psi_b = zb$ and $\psi_b \vert_A = \mathrm{id}_A$ satisfies
  $\psi_b \in \mathrm{Stab}_{\mathrm{Aut}(V)}(x_2, \ldots, x_k)$.
  This gives
  $\mu_G(x_1.\mathrm{Stab}_{\mathrm{Aut}(V)}(x_2,\ldots,x_k)) \ge
  \mu(zA) = m^{-1} > 0$, with positive probability.  Hence $G$ is not
  $k$-$\Aut$-orbit thin.
\end{ex}

The next proposition illustrates that the set of positive integers $k$
such that a given profinite group $G$ is $k$-$\Aut$-orbit thin can
display more interesting patterns.

\begin{prop}
  \label{prop:non-ab-free-AOT}
  Let $p$ be a prime.  Let $F = \langle a_1, \ldots, a_d \rangle$ be a
  free pro-$p$ group of finite rank $d \ge 2$, and set
  \[
    I = I_{p,d} = \{ \mathrm{d}(E) \mid E \le_\mathrm{o} F \} = \{ 1 +
    (d-1) p^m \mid m \in \N_0 \}.
  \]
  For $k \in \N$, we claim that $F$ is $k$-$\Aut$-orbit thin if and
  only if $k \not\in I$.
\end{prop}  

\begin{proof}
  First suppose that $k \in I$, i.e., of the form $k = 1 + (d-1) p^m$
  for some $m \in \N_0$.  We choose an open subgroup
  $E \le_\mathrm{o} F$ of index $\lvert F : E \rvert = p^m$.  The
  Schreier formula shows that $E = \langle b_1, \ldots, b_k \rangle$
  is a free pro-$p$ group of rank~$k$.  With positive probability, $k$
  random elements $x_1, x_2, \ldots, x_k$ of $F$ satisfy
  $x_i \equiv_{\Phi(E)} b_i$ for $1 \le i \le k$, where
  $\Phi(E) \le_\mathrm{o} E$ denotes the Frattini subgroup of~$E$.  In
  this situation $V = \langle x_1, \ldots, x_k \rangle = E$ and for
  every $z \in \Phi(E)$ there exists an automorphism
  $\alpha \in \Aut(V)$ such that $x_1 \alpha = x_1 z$ and
  $x_i \alpha = x_i$ for $2 \le i \le k$.  This shows that, with
  positive probability,
  $\mu_F(x_1.\St_{\Aut(V)}(x_2,\ldots,x_k)) \ge p^{-m} \mu_E(x_1
  \Phi(E)) > 0$.  Thus $F$ is not $k$-$\Aut$-orbit thin.
  
  Now suppose that $k \not\in I$.  We consider $k$ random elements
  $x_1,\ldots,x_k$ in $F$ and set $V = \langle x_1,\ldots,x_k\rangle$.
  If $V$ is not open in~$F$, then we arrive directly at
  \[
    \mu_F \bigl( x_1.\mathrm{Stab}_{\mathrm{Aut}(V)}(x_2,\ldots,x_k)
    \bigr) \le \mu_F(V) = 0.
  \]
  Hence we may suppose that $V \le_\mathrm{o} F$ is open of index
  $\lvert F:V \rvert = p^m$, say, and we work with conditional
  probabilities subject to this event.  The Schreier formula shows
  that $V$ is a free pro-$p$ group of rank $r = 1 + (d-1) p^m$, and
  accordingly $V^\mathrm{ab} = V/[V,V] \cong \Z_p^{\, r}$ is a free
  abelian pro-$p$ group of rank~$r$.  Moreover,
  $k \ge \mathrm{d}(V) = r$ and $k \not\in I$ imply that $k-1 \ge r$.
  Since $(x_1, \ldots, x_k)$ is random among all generating $k$-tuples
  of~$V$, its image $(\overline{x_1}, \ldots, \overline{x_k})$ in
  $V^\mathrm{ab} \times \overset{k}{\ldots} \times V^\mathrm{ab}$ is
  random among all generating $k$-tuples of $V^\mathrm{ab}$; indeed,
  the Haar measure on $V^\mathrm{ab}$ is the push-forward of the Haar
  measure on~$V$, and $x_1, \ldots, x_k$ generate the pro-$p$ group
  $V$ if and only if they generate $V$
  modulo~$[V,V] \subseteq \Phi(V)$.  We saw in
  \eqref{equ:gen-open-alm-surely} that $Q(\Z_p^{\, r},r) =1$; since
  $V^\mathrm{ab} \cong \Z_p^{\, r}$ and $k-1 \ge r$, this implies that
  $Q(V^\mathrm{ab}, k-1) = 1$.  Let $T$ denote a transversal for
  $\Phi(V^\mathrm{ab})$ in $V^\mathrm{ab}$ so that
  $\lvert T \rvert = p^r$.  By considering the disjoint decomposition
  \[
    V^\mathrm{ab} \times \overset{k}{\ldots} \times V^\mathrm{ab} =
    \bigsqcup\limits_{(t_1, \ldots, t_k) \in T^k} t_1
    \Phi(V^\mathrm{ab}) \times \ldots \times t_k \Phi(V^\mathrm{ab})
  \]
  into finitely many $\Phi(V^\mathrm{ab})$-coset `parallelepipeds',
  each of measure $\lvert T \rvert^{-k} = p^{-rk}$, we see that, for
  random elements $y_1, \ldots, y_k$ in $V^\mathrm{ab}$,
  \begin{multline*}
    \mathrm{Prob} \bigl( \langle y_2, \ldots, y_k \rangle
    \le_\mathrm{o} V^\mathrm{ab} \; \text{and} \;  y_i \in t_i\Phi(V^\mathrm{ab}) \text{ for all } i \in \{1,
    \ldots, k\} 
     \bigr) = \lvert T \rvert^{-k}, \\
    \text{for each $(t_1,\ldots,t_k) \in T^k$;}
  \end{multline*}
  whether or not $y_1, \ldots, y_k$ generate $V^\mathrm{ab}$ depends
  only on the parallelepiped that they lie in, and hence we obtain the
  conditional probability
  \[
    \mathrm{Prob} \bigl( \langle y_2, \ldots, y_k \rangle
    \le_\mathrm{o} V^\mathrm{ab} \mid \langle y_1, \ldots, y_k \rangle
    = V^\mathrm{ab} \bigr) = 1.
  \]
  This shows that
  $\langle \overline{x_2}, \ldots, \overline{x_k} \rangle $ is an open
  subgroup of $V^\mathrm{ab}$, almost surely. As in
  Example~\ref{ex:free-ab-k-AOT} we conclude that
  $\mathrm{Stab}_{\mathrm{Aut}(V)}(x_2,\ldots,x_k) \le
  \mathrm{C}_{\mathrm{Aut}(V)}(V/[V,V])$ so that
  \[
    \mu_F( x_1.\mathrm{Stab}_{\mathrm{Aut}(V)}(x_2,\ldots,x_k)) \le
    \mu_F(x_1 [V,V]) = 0,
  \]
  almost surely.
\end{proof}

The following lemma asserts that automorphism orbit thinness is
inherited by open subgroups; the proof of its contrapositive is
immediate.

\begin{lem}
  Let $G$ be a profinite group, and let $k \in \N$.  If $G$ is
  $k$-$\Aut$-orbit thin, then so is every open subgroup
  $H \le_\mathrm{o} G$.
\end{lem}

In contrast, being $k$-$\Aut$-orbit thin does not
necessarily pass from an open subgroup $H \le_\mathrm{o} G$ to the
larger group~$G$; this is illustrated by
Examples~\ref{ex:free-ab-k-AOT} and~\ref{ex:virt-procyc-AOT}.  Next we
provide a general way for producing examples of groups that are
automorphism orbit thin: in preparation for the proof of
Theorem~\ref{thm:general}, we establish the following proposition,
whose proof is based on \cite[Lem.~5.4]{DDMS}.

\begin{prop} \label{prop:Q-implies-thin} Let $G$ be an infinite
  profinite group such that every open subgroup $H \le_\mathrm{o} G$
  contains an open normal subgroup $N \trianglelefteq_\mathrm{o} G$
  with finite centre $\mathrm{Z}(N)$, and suppose that
  $k = \pvr(G) < \infty$.  Then $G$ is $(k+1)$-$\Aut$-orbit thin.
\end{prop}

\begin{proof}  
  Let $x_1, \ldots, x_{k+1}$ be random elements of~$G$.  We set
  $V = \langle x_1, \ldots, x_{k+1} \rangle$ and
  $W = \langle x_2, \ldots, x_{k+1} \rangle$.  Being generated by
  $k = \pvr(G)$ randomly picked elements, $W$ is almost surely open
  in~$G$.  In this situation, we are to show that, almost surely,
  \begin{equation}\label{eq:meas_stab}
    \mu_G\left( x_1.\St_{\mathrm{Aut}(V)}(W) \right) = 0,
  \end{equation}
  where
  $\St_{\mathrm{Aut}(V)}(W) =
  \St_{\mathrm{Aut}(V)}(x_2,\ldots,x_{k+1})$ denotes the elementwise
  stabiliser.  As $W$ is open in~$G$, there exists
  $N \trianglelefteq_\mathrm{o} G$ with $N \subseteq W$ and
  $\mathrm{Z}(N)$ finite.  Then $\St_{\mathrm{Aut}(V)}(W)$ acts
  trivially on the open normal subgroup~$N$ and, moreover,
  $\St_{\mathrm{Aut}(V)}(W)$ has an open subgroup with trivial induced
  action on $V/N$.  Using \cite[Lem.~5.4]{DDMS}, we see that
  $\St_{\mathrm{Aut}(V)}(W)$ embeds as a closed subgroup into the
  finite group~$\Aut(V/N) \times \mathrm{Z}(N)^k$.  In particular, the
  orbit $x_1 . \St_{\mathrm{Aut}(V)}(W)$ is finite and
  \eqref{eq:meas_stab} is satisfied.
\end{proof}

Examples of $2$-$\Aut$-orbit thin hereditarily just infinite profinite
groups are given in Section~\ref{sec:lietype}.  Here we prove the main
auxiliary result about direct products of such groups.

\begin{prop}\label{prop:2cases}
  Let $G = G_1 \times G_2$ be the direct product of two hereditarily
  just infinite profinite groups that are commensurable to one another
  and not abelian-by-finite.  Let $k \in \N$ be such that
  $Q(G_1,k) = Q(G_2, k) = 1$ and that $G_1$ is $k$-$\Aut$-orbit thin.
  Then $G$ satisfies $Q(G, k)=1$.
\end{prop}

\begin{proof}
  We consider $k$ random elements $g_1, \ldots, g_k$ in
  $G_1\times G_2$, and write
  \[
    g_1 = x_1y_1, \quad \ldots, \quad g_k = x_k y_k \qquad \text{with
      $x_1, \ldots, x_k \in G_1$ and $y_1, \ldots, y_k \in G_2$.}
  \]
  Almost surely $V_1 = \langle x_1,\ldots x_k\rangle$ is open in $G_1$
  and therefore hereditarily just infinite; the same reasoning applies
  to $V_2 = \langle y_1,\ldots, y_k \rangle$ in~$G_2$.  Moreover, in
  that situation $V = \langle x_1 y_1, \ldots, x_k y_k\rangle$ is a
  subdirect subgroup of $V_1 \times V_2$.  Thus, by
  Lemma~\ref{lem:goursat}, there exist subgroups
  $N_1\trianglelefteq_\mathrm{c} V_1$,
  $N_2\trianglelefteq_\mathrm{c} V_2$ with
  $N_1\times N_2 = N_1 N_2 \le_\mathrm{c} V$ and an isomorphism
  $\varphi \colon V_1/N_1\to V_2/N_2$.  Still assuming that $V_1$ and
  $V_2$ are hereditarily just infinite, we deduce that either $V$ is
  open in $V_1 \times V_2$, or $N_1 = N_2 = \{1\}$ and
  $V_1 \cong V_2$.

  From this analysis we conclude that
  $1- Q(G_1\times G_2, k) = \mu_{(G_1\times G_2)^k}(\mathcal{E})$
  where
  \begin{multline}
    \mathcal{E} = \Bigl\{ \left( x_i x_i^{\, \varphi} \right)_{i=1}^k \in
    (G_1\times G_2)^k \mid (x_i)_{i=1}^k \in G_1^{\, k} \text{ such
      that } V_1 = \langle x_1, \ldots, x_k
    \rangle \le_\mathrm{o} G_1 \\
    \text{ and } \varphi \colon V_1 \to V_2 \text{ an isomorphism onto
      an open subgroup } V_2 \le_\mathrm{o} G_2 \Bigr\}.
  \end{multline}
  We denote by $\chi_A$ the indicator function of a subset
  $A \subseteq B$, where $B$ is suitably large, usually easily
  understood from the context; thus $\chi_A(x) = 1$ for $x \in A$ and
  $\chi_A(x) = 0$ for $x \not\in A$.  By a weak form of Fubini's
  Theorem (compare \cite[III~\S 4.1, Thm.~2]{Bo04} and \cite[V~\S 8.4,
  Thm.~1]{Bo04}),
  we obtain
  \begin{multline}\label{eq:integral}
    \mu_{(G_1\times G_2)^k}(\mathcal{E}) = \int_{(G_1\times G_2)^k}
    \chi_{\mathcal{E}} (\mathbf{z}) \,\dif\mu_{(G_1\times
      G_2)^k}(\mathbf{z}) \\
    = \int_{G_1^{\, k}} \left( \int_{G_2^{\, k}}
      \chi_{\mathcal{E}} (\mathbf{x}, \mathbf{y}) \,\dif\mu_{G_2^{\,
          k}}(\mathbf{y}) \right) \dif\mu_{G_1^{\, k}}(\mathbf{x}).
  \end{multline}
  Therefore, it suffices to show that the inner integral on the
  right-hand side is null almost surely in
  $\mathbf{x} \in G_1^{\, k}$.

  We fix a $k$-tuple $\boldsymbol{x} = (x_1,\ldots,x_k)\in G_1^{\, k}$
  and set $V_1=\langle x_1,\ldots,x_k\rangle$.  Almost surely $V_1$ is
  open in $G_1$ so that we may assume $V_1 \le_\mathrm{o} G_1$.  By
  \cite[Cor.~2.5]{Re10}, the just infinite group $G_2$ is countably
  based.  In particular, the set $\mathcal{V}$ of all open subgroups
  $V_2 \le_\mathrm{o} G_2$ with $V_2 \cong V_1$ is
  countable. Moreover, we have
  $\mu_{G_2^{\,k}}(X) \le \mu_{V_2^{\,k}}(X)$ for
  $V_2 \in \mathcal{V}$ and all measurable subsets
  $X \subseteq V_2^k$.  For each $V_2\in \mathcal{V}$, let
  $\mathrm{Iso}(V_1,V_2)$ denote the set of all isomorphisms
  $\varphi \colon V_1\to V_2$.  Then the inner integral on the
  right-hand side of \eqref{eq:integral}, for our given $\boldsymbol{x}$,
  is bounded above by
  \begin{equation}\label{eq:integral2}
    \sum_{V_2\in \mathcal{V}}
    \mu_{V_2^{\, k}} \left( \{ 
      (x_1^{\, \varphi}, \ldots, x_k^{\, \varphi}) \mid \varphi \in
      \mathrm{Iso}(V_1,V_2) \}  \right). 
  \end{equation}
  
  It suffices to show that each summand in \eqref{eq:integral2} is
  zero, almost surely in $\boldsymbol{x} \in G_1^{\, k}$.  We fix a
  subgroup $V_2\in \mathcal{V}$ and one particular isomorphism
  $\psi \colon V_1\to V_2$.  For every isomorphism
  $\varphi \colon V_1\to V_2$, the composed map $\varphi \psi^{-1}$ is
  an automorphism of~$V_1$.  Furthermore, we observe that
  $\mu_{V_2^k}(X) = \mu_{V_1^k}(X \psi^{-1})$ for all measurable
  subsets $X \subseteq V_2^{\,k}$.  This gives
  \begin{equation*}
    \mu_{V_2^{\,k}} \left( \{ (x_1^{\,\varphi}, \ldots, x_k^{\,\varphi}) \mid
      \varphi \in \mathrm{Iso}(V_1,V_2) \} \right) = \mu_{V_1^{\,k}}
    \left( \{ (x_1^{\,\alpha}, \ldots, x_k^{\,\alpha}) \mid
      \alpha \in \Aut(V_1) \} \right).
  \end{equation*}
  We write $\boldsymbol{x}.\alpha = (x_1^{\,\alpha}, \ldots, x_k^{\,\alpha})$ to
  denote the image of $\boldsymbol{x} = (x_1, \ldots, x_k) \in V_1^{\,k}$
  under the diagonal action of $\alpha \in \Aut(V_1)$.  Applying
  Fubini's Theorem once more, we obtain
  \begin{multline}\label{eq:integral3}
    \int_{V_1^{\,k}}\chi_{\boldsymbol{x}.\Aut(V_1)}(z_1,\ldots,z_k)
    \,\dif\mu_{V_1^{\,k}}(z_1,\ldots,z_k) \\
    = \int_{V_1^{\, k-1}} \left( \int_{V_1}
      \chi_{\boldsymbol{x}.\Aut(V_1)}(z_1,\ldots,z_k) \,\dif
      \mu_{V_1}(z_1)\right) \,\dif \mu_{V_1^{\, k-1}}(z_2, \ldots,
    z_k).
  \end{multline}
  
  It is enough to focus on the innermost integral on the right-hand
  side of~\eqref{eq:integral3} and to prove that this is zero, for
  each $(z_2,\ldots,z_k) \in V_1^{\, k-1}$ such that there exists
  $\beta \in \Aut(V_1)$ with $x_i^{\, \beta} = z_i$ for
  $2 \le i \le k$. Since the probability measure $\mu_{V_1^k}$ is
  invariant under automorphisms, in this situation we deduce that
  \begin{multline}\label{eq:integral4}
    \mu_{V_1}\left( \left\{ x_1^{\,\alpha} \mid \alpha \in \Aut(V_1)
        \text{ with
        } x_i^{\, \alpha} = z_i \text{ for } 2 \le  i \le k \right\} \right) \\
    = \mu_{V_1}\left( \left\{ x_1^{\,\alpha \beta^{-1}} \mid \alpha
        \in \Aut(V_1) \text{ with } x_i^{\, \alpha} = x_i^{\, \beta} \text{ for }
        2 \le i \le k \right\} \right) \\
    = \mu_{V_1} \left( x_1. \St_{\Aut(V_1)}(x_2,\ldots,x_k) \right).
  \end{multline}
  Such a measure is almost surely zero, because $G_1$ is
  $k$-$\Aut$-orbit thin.
\end{proof}

\begin{proof}[Proof of Theorem~\ref{thm:general}]
  The assertion follows from combining Corollary~\ref{cor:2Q} with
  Propositions~\ref{prop:Q-implies-thin}, \ref{prop:2cases} from the
  current section and Proposition~\ref{prop:noncomm} from the
  introduction.
\end{proof}


\section{A sufficient condition for automorphism orbit
  thinness}\label{sec:autorbthin}

A profinite group $G$ is said to be \emph{small} if, for each positive
integer~$n$, it has only finitely many open subgroups of index~$n$.
If $G$ is small, it has a filtration $G = G_1 \geq G_2 \geq \ldots$
consisting of open characteristic subgroups such that
$\bigcap_{i \in \N} G_i = 1$.  For $i \in \N$, we set
\[
  A_i = \mathrm{C}_{\Aut(G)}(G/G_i) = \{ \alpha \in \Aut(G) \mid
  \forall x \in G : x^\alpha \equiv_{G_i} x
  \}.
\]
These groups form a filtration $\Aut(G) = A_1 \ge A_2 \ge \ldots$ of
$\Aut (G)$ by normal finite-index subgroups such that
$\bigcap_{i \in \N} A_i = 1$.  It is straightforward to check that
$\Aut(G)$ is a complete topological group with respect to the topology
induced by this filtration: $\Aut(G)$ carries the structure of a
profinite group, with $\{ A_i \mid i \in \N \}$ forming a base of open
neighbourhoods of~$1$.  Moreover, if $G$ has trivial centre
$\mathrm{Z}(G)=1$, then $G$ naturally embeds into $\Aut(G)$ as a closed
normal subgroup~$\dot G =\Inn(G) \cong G$, via inner automorphisms.

The \emph{virtual centre} of $G$ is defined as
\[
  \mathrm{VZ}(G) = \{ g \in G \mid \mathrm{C}_G(g) \le_\mathrm{o} G
  \};
\]
this is a topologically characteristic subgroup of $G$, but in general
it need not be closed.  We are to consider situations where
$W \le_\mathrm{o} V \le_\mathrm{o} G$.  For $L \le \Aut(V)$ we write
\[
  L_W = \{ \alpha \in L \mid W\alpha = W \}
\]
for the set-wise stabiliser of~$W$.  Restriction to $W$ yields a
natural map $L_W \to (L_W)_{\vert W} \le \Aut(W)$ and, in combination
with reduction modulo $\Inn(W)$, we obtain a homomorphism
$L_W \to \Out(W)$ to the outer automorphism group
$\Out(W) = \Aut(W)/\Inn(W)$.

\begin{lem}\label{lem:finindex}
  Let $G$ be a small infinite profinite group with finite virtual
  centre $\mathrm{VZ}(G)$.  Let $k \in \N$ with $k \ge 2$, and let
  $x_1, \ldots, x_k \in G$ such that
  $V = \langle x_1, \ldots, x_k \rangle \le_\mathrm{o} G$.  Let
  $L = \St_{\Aut(V)}(x_2,\ldots,x_k) \le_\mathrm{c} \Aut(V)$, and
  suppose that $W \le_\mathrm{o} V$ is such that the image of $L_W$ in
  $\Out(W)$ is finite.  Then $\mu_G(x_1.L)=0$ holds.
\end{lem}

\begin{proof}
  We set $A = \Aut(V)_W$ and write
  \[
    \Inn(V,W) = \{ \gamma \mid \gamma \colon V \to V, z \mapsto z^w
    \text{ for suitable } w \in W \} \le \Inn(V)
  \]
  for the subgroup consisting of all automorphisms that arise from
  conjugation by elements of~$W$.  We observe that
  $\Inn(V,W) \trianglelefteq A$ and that the kernels of the natural
  surjections $W \to \Inn(V,W)$ and $W \to \Inn(W)$ are finite, as
  $\mathrm{C}_W(V) \le \mathrm{Z}(W) \le \mathrm{VZ}(G)$ are finite.
  Consequently, $\Inn(V,W)$ naturally surjects onto $\Inn(W)$ with
  finite kernel.

  Since $G$ is small, so is $V$; in particular,
  $A \le_\mathrm{o} \Aut(V)$ and
  $\lvert L : L_W \rvert = \lvert L : L \cap A \rvert < \infty$.  We
  set
  \[
    B = L_W  \Inn(V,W) \le A
  \]
  and show below that
  \begin{equation} \label{equ:two-indices} \lvert B : L_W \rvert =
    \infty \qquad \text{and} \qquad \lvert B : \Inn(V,W) \rvert <
    \infty.
  \end{equation}

  Similar to the situation described at the beginning of the section,
  we fix a filtration $V = V_1 \ge V_2 \ge \ldots$ consisting of
  characteristic open subgroups and a corresponding filtration
  $A = A_1 \ge A_2 \ge \ldots$,
  where
  \[
    A_i = \{ \alpha \in A \mid \alpha \text{ induces the identity
      on } V/V_i \} \trianglelefteq_\mathrm{o} A.
  \]
  For $i \in \N$, we set
  $B_i = B \cap A_i \trianglelefteq_\mathrm{o} B$ and observe that
  $z.B_i \subseteq z V_i$ for all $z \in V$.  Recall that
  $\lvert L : L_W \rvert < \infty$ and let $S$ be a left transversal
  to $L_W$ in $L$.  Moreover, observe that
  $\lvert L_W B_i \colon B_i \rvert < \lvert A : A_i \rvert < \infty$.
  Let $T_i$ be a left transversal to $B_i$ in $L_W B_i$. Then we see
  that
  \begin{multline*}
    \mu_G(x_1. L) \le \mu_G\left(\bigcup_{\sigma \in S} \bigcup_{\tau
        \in T_i} (x_1 \sigma\tau). B_i\right) \le \sum\limits_{\sigma
      \in S, \, \tau \in T_i} \mu_G \bigl( (x_1 \sigma \tau) V_i
    \bigr) \\ \le \frac{\lvert L : L_W \rvert \lvert L_W B_i : B_i
      \rvert}{\lvert G : V_i \vert} = \frac{\lvert L : L_W
      \rvert}{\lvert G : V \rvert} \frac{\lvert L_W B_i : B_i
      \rvert}{\lvert V : V_i \vert}.
  \end{multline*}
  Writing $W_i = W \cap V_i$, we observe that
  \[
    \lvert W : W_i \rvert \ge \lvert \Inn(V,W) : \Inn(V,W_i) \rvert =
    \frac{\lvert B : \Inn(V,W_i) \rvert}{\lvert B : \Inn(V,W) \rvert}.
  \]
  Furthermore, $\Inn(V,W_i) \le B_i$ implies
  \[
    \lvert B : B_i \rvert \le \lvert B : \Inn(V,W_i) \rvert \underbrace{\lvert V :
    V_i\rvert / \lvert W : W_i
      \rvert}_{\ge 1},
  \]
  and we deduce that
  \[
    \frac{1}{\lvert V : V_i\rvert} \le \frac{\lvert W : W_i
      \rvert}{\lvert V : V_i\rvert} \frac{\lvert B : \Inn(V,W)
      \rvert}{\lvert B : \Inn(V,W_i) \rvert} \le \frac{\lvert B :
      \Inn(V,W) \rvert}{\lvert B : B_i \rvert}.
  \]
  We combine these considerations and obtain
  \begin{equation} \label{equ:mu-yL-le-mu-LBi} \mu_G(x_1.L) \le
    \frac{\lvert L : L_W \rvert}{\lvert G : V \rvert} \frac{\lvert L_W
      B_i:B_i \rvert}{\lvert B : B_i \rvert} \, \lvert B : \Inn(V,W)
    \rvert = \frac{\lvert L : L_W \rvert}{\lvert G : V \rvert}
    \frac{\lvert B : \Inn(V,W) \rvert}{\lvert B : L_W B_i \rvert}.
  \end{equation}
  From \eqref{equ:two-indices} we see that the second factor
  $\lvert B : \Inn(V,W) \rvert / \lvert B : L_W B_i \rvert$ on the
  right-hand side of \eqref{equ:mu-yL-le-mu-LBi} tends to $0$ as
  $i \to \infty$.  This yields $\mu_G(x_1.L) =0$.

  \medskip

  It remains to justify \eqref{equ:two-indices}.  Recall that
  $\mathrm{C}_W(V) \le \mathrm{VZ}(G)$ is finite.  First observe that
  \begin{multline*}
    \lvert B : L_W \rvert = \lvert L_W \Inn(V,W) : L_W \rvert = \lvert
    \Inn(V,W) : L \cap \Inn(V,W) \rvert \\
    \ge \frac{\lvert W : \mathrm{C}_W(x_2, \ldots, x_k) \rvert}{\lvert
      \mathrm{C}_W(V) \rvert}.
  \end{multline*}
  If $x_2, \ldots, x_k$ were contained in $\mathrm{VZ}(V)$, then the
  infinite group $V = \langle x_1 \rangle\, \mathrm{VZ}(V)$ would be
  finite-by-cyclic and hence abelian-by-finite, in contradiction to
  $\mathrm{VZ}(V)$ being finite.  This implies that
  $\lvert W : \mathrm{C}_W(x_2,\ldots,x_k) \rvert = \infty$ and hence
  $\lvert B : L_W \rvert = \infty$.

  Finally, we show that $\lvert B : \Inn(V,W) \rvert < \infty$.  For
  $\alpha \in A$ we write
  $\widetilde{\alpha} = \alpha_{\vert W} \in \Aut(W)$.  Then
  $\widetilde{B} = \widetilde{L}_W \Inn(W)$ and our assumptions give
  $\lvert \widetilde{B} : \Inn(W) \rvert < \infty$.  Hence it suffices to
  show that the kernel of the homomorphism $A \to \Aut(W)$,
  $\alpha \mapsto \widetilde{\alpha}$, namely
  \[
    \{ \alpha \in A \mid \widetilde{\alpha} = \mathrm{id}_W \},
  \]
  is finite.  Consider $\alpha \in A$ such that
  $\widetilde{\alpha} = \mathrm{id}_W$.  In particular, $\alpha$ belongs to
  the group
  $\mathrm{TAut}(V) = \{ \beta \in \Aut(V) \mid \mathrm{C}_V(\beta)
  \le_\mathrm{o} V \}$ of virtually trivial automorphisms of~$V$;
  compare with \cite[Sec.~2.3]{BaErWe11}.  For $z \in V$ let
  $\gamma_z \in \Inn(V)$ denote conjugation by~$z$.  We observe that
  \[
    \gamma_{z^{-1}z^\alpha} = [\gamma_z,\alpha] \in \Inn(V) \cap
    \mathrm{TAut}(V) = \{ \gamma_y \mid y \in \mathrm{VZ}(V) \}.
  \]
  Consequently each such $\alpha$ defines a map
  $V \to \mathrm{VZ}(V)$, $z \mapsto z^{-1} z^\alpha$ which is
  constant on right $W$-cosets.  This leaves only
  $\lvert V : W \rvert \lvert \mathrm{VZ}(V) \rvert < \infty$
  possibilities for~$\alpha$.
\end{proof}


\begin{cor}\label{cor:aot_finout}
  Let $G$ be a just infinite profinite group that is not
  abelian-by-finite and which admits a base of neighbourhoods of the
  identity $1$ consisting of open subgroups $W \le_\mathrm{o} G$ with
  finite outer automorphism groups $\Out(W) = \Aut(W)/\Inn(W)$.  Then
  $G$ is $k$-$\Aut$-orbit thin for every $k \in \N$ with $k \ge 2$.
\end{cor}

\begin{proof}
  By \cite[Cor.~2.5]{Re10}, the group $G$ is small.  In view of
  Lemma~\ref{lem:finindex} it suffices to show that
  $\mathrm{VZ}(G) = 1$.

  For a contradiction, assume that $\mathrm{VZ}(G) \ne 1$.  
The topological closure $K$ of the subgroup $\mathrm{VZ}(G)$ in $G$ is a non-trivial closed normal subgroup, hence open in the just infinite group $G$.  Furthermore, $\mathrm{Z}(K)$ is a closed normal subgroup of $G$, but cannot be open since $G$ is not abelian-by-finite.  Since $\mathrm{VZ}(G)$ is dense in $K$, we deduce that $\mathrm{Z}(\mathrm{VZ}(G)) \subseteq \mathrm{Z}(K) = 1$.  Hence, a result of Baer (\cite[Thm.~14.5.6]{Ro}) shows that $\mathrm{VZ}(G)$ is torsion.  
  By Dicman's lemma \cite[Lem.~14.5.7]{Ro},
  the finitely many conjugates of any non-trivial element
  $g \in \mathrm{VZ}(G)$ generate a non-trivial finite closed normal
  subgroup of~$G$, a contradiction.
\end{proof}

Using results of Ershov~\cite{Er10} and Klopsch~\cite{Kl00}, we apply
Corollary~\ref{cor:aot_finout} to deduce that the Nottingham group
\[
  \mathcal{N}_q = \Aut^1(\F_q(\!(t)\!)\;\!\!) = \{ \varphi \in
  \Aut(\F_q(\!(t)\!)\;\!\!) \mid \varphi_{|\F_q} = \mathrm{id}_{\F_q}
 \;\text{ and }\; t^{\varphi} \equiv t \;\mathrm{mod}\; t^2 \F_q[\![t]\!] \}
\]
is $2$-$\Aut$-orbit thin for finite fields $\F_q$ of characteristic at
least~$5$.

\begin{prop} \label{prop:Nott-2-aut-orb-thin} Let $\F_q$ be a finite
  field of characteristic at least~$5$.  Then the Nottingham group
  $\mathcal{N}_q = \Aut^1(\F_q(\!(t)\!)\;\!\!)$ is $k$-$\Aut$-orbit thin for
  all $k \in \N$ with $k \ge 2$.
\end{prop}

\begin{proof}
  We show that Corollary~\ref{cor:aot_finout} can be applied.  It is
  well known that $G = \mathcal{N}_q$ is hereditarily just infinite
  and not abelian-by-finite.  Let $W \le_\mathrm{o} G$ be a
  characteristic open subgroup.  By~\cite[Thm.~1.2]{Er10}, the
  homomorphism $\Aut(G) \to \Aut(W)$, $\varphi \mapsto \varphi_{| W}$
  is an isomorphism and, by~\cite[Thm.~1.1]{Kl00}, the outer
  automorphism group $\Out(G)$ is finite.  This implies that
  $\lvert \Out(W) \rvert \le \lvert \Out(G) \rvert \lvert G:W \rvert <
  \infty$.
\end{proof}

We recall that it is a long-standing problem if $\pvr(\mathcal{N}_q)$
is finite; compare with \cite[Probl.~20]{Sh00}.  It could even be that
every hereditarily just infinite profinite group $G$ has finite
probabilistic virtual rank.  In view of
Propositions~\ref{prop:Q-implies-thin}
and~\ref{prop:Nott-2-aut-orb-thin}, it is natural to consider the
following related, but possibly rather challenging problem.

\begin{quest}
  Is every hereditarily just infinite profinite group $k$-$\Aut$-orbit
  thin for suitable $k \ge 2$?
\end{quest}

Theorem~\ref{thm:autorbthin}, which we prove in the next section,
provides further examples of hereditarily just infinite profinite
groups  which are $2$-$\Aut$-orbit thin.

\begin{rmk-no-number}
  In \cite[Sec.~5.3, item 2]{BaErWe11} it is erroneously claimed that
  every hereditarily just infinite group $G$ `of anisotropic type' has
  finite outer automorphism group (which would have allowed us to
  apply Corollary~\ref{cor:aot_finout}).  A counter-example to this
  assertion is provided by the group $G = \SL_1(\mathbf{D}_p)$ of
  reduced norm-$1$ elements in a non-split quaternion algebra
  $\mathbf{D}_p$ over the local field~$F=\mathbb{F}_p(\!(t)\!)$.  In
  fact, from \cite[Cor.~0.3]{Pi98} we see that the infinite group
  $\mathrm{Aut}(F)$ embeds into $\mathrm{Aut}(G)$; compare with
  Section~\ref{sec:lietype}.  It is currently unknown if groups such as
  $\SL_1(\mathbf{D}_p)$ are automorphism orbit thin.
\end{rmk-no-number}


\section{\texorpdfstring{$\Aut$}{Aut}-orbit thin simple algebraic
  groups}\label{sec:lietype}

In this section we establish Theorem~\ref{thm:autorbthin}, which
states that, over non-archimedean local fields~$F$, the open compact
subgroups $G$ of groups $\mathsf{G}(F)$ of $F$-rational points of
\emph{split} simply connected absolutely simple algebraic groups are
$2$-$\Aut$-orbit thin.

\begin{rmk-no-number}
  We observe that if $G$ is a hereditarily just infinite $p$-adic
  analytic profinite group, then \cite[Cor.~12]{MaSh96} and
  \cite[Thm.~3.19]{DDMS} show that $\pvr(G)\le \dim(G)+2$. Thus, $G$
  is $(\dim(G)+3)$-$\Aut$-orbit thin. It would be interesting to
  develop similar tools to deal with algebraic groups in positive
  characteristic; currently, we need to proceed differently.
\end{rmk-no-number}

Let $F$ be a non-archimedean local field and let $\mathsf{G}$ be a
connected, simply connected absolutely simple (smooth) linear
algebraic group defined over~$F$.  The group $\mathsf{G}(F)$ of
$F$-rational points is a totally disconnected locally compact group.
Every open compact subgroup $G$ of $\mathsf{G}(F)$ such that
$\mathrm{Z}(\mathsf{G}(F)) \cap G = 1$ is a hereditarily just infinite
profinite group that is not abelian-by-finite; see~\cite[Chap.~IV,
Thm.~4.9]{Ma91}.  As in~\cite{BaErWe11}, we refer to such a group $G$
as a \emph{hereditarily just infinite profinite group of Lie type}; if
$\mathsf{G}$ is split, we say that $G$ has \emph{split Lie type}.
From \cite[Cor.~0.3]{Pi98} (or \cite[Thm.~3.11]{BaErWe11}), it is
known that the automorphism group of $\mathsf{G}(F)$ is isomorphic to
$(\mathsf{Aut}(\mathsf{G}))(F) \rtimes \Aut(F)$.

For our purposes it is convenient to fix an embedding of $\mathsf{G}$
into $\GL_n$, for some $n \in \N$, so that we can regard
$\mathsf{G}(F)$ as a subgroup of~$\GL_n(F)$.

\begin{lem}\label{lem:char_poly}
  Let $G$ be a hereditarily just infinite profinite group of Lie type,
  with $G \le_\mathrm{o} \mathsf{G}(F) \le \GL_n(F)$ as above.  Let
  $f \in F[X]$.  Then the probability that the characteristic
  polynomial of a random element of $G$ equals $f$ is zero.
\end{lem}

\begin{proof}
  The map
  \[
    \chi \colon \mathsf{G}(F) \to \{ f \in F[X] \mid \text{$f$ monic
      of degree $n$}\}, \quad x \mapsto \chi_x,
  \]
  which maps $x$ to its characteristic polynomial $\chi_x$ is induced
  by a natural morphism $\dot\chi \colon \mathsf{G} \to \mathbb{A}^n$
  between affine varieties.  In particular, the pre-image of any fixed
  monic polynomial $f \in F[X]$ of degree $n$ defines a subvariety
  $\mathsf{W}$ of $\mathsf{G}$.

  Clearly, the characteristic polynomial of the identity element of
  $\mathsf{G}$ is $(X-1)^n$.  Since $\mathsf{G}$ is simple, it is not
  unipotent and there are elements $x \in \mathsf{G}(F)$ whose
  characteristic polynomial is not $(X-1)^n$.  Hence the pre-image of
  any $f \in F[X]$ is a proper (possibly empty) subvariety of
  $\mathsf{G}$, and $\mathsf{W}(F) \subsetneqq \mathsf{G}(F)$.

  Now, by \cite[Lem.~2.5.1]{Ma91} and \cite[Lem.~2.5.2]{Ma91}, the
  $F$-rational points of any proper subvariety of $\mathsf{G}$ form a
  null set with respect to the Haar measure on $\mathsf{G}(F)$,
  irrespective of normalisation.  The Haar measure on $G$ is the
  restriction of a suitably normalised Haar measure $\mu$ on
  $\mathsf{G}(F)$, and the claim follows.
\end{proof}

In preparation for the proof of Theorem~\ref{thm:autorbthin}, we
establish a basic lemma about automorphisms of the local field~$F$.
In characteristic zero, $F$ is a finite extension of $\Q_p$ and
$\Aut(F)$ is finite; a fortiori, $\St_{\Aut(F)}(a)$ is finite for
every $a \in F$.  In positive characteristic, $F \cong \F_q(\!(t)\!)$
for some prime power $q$ and $\Aut(F)$ is an infinite virtually
pro-$p$ group.  But our next lemma proves that stabilisers of elements
are still finite.

\begin{lem}\label{lem:stab_field_aut}
  Let $F = \F_q(\!(t)\!)$ for some prime power $q$, and let
  $a \in F \smallsetminus \F_q$ be a non-constant element.  Then the
  stabiliser $\St_{\Aut(F)}(a)$ is finite.
\end{lem}

\begin{proof}
  Replacing $a$ by $a^{-1}$, if necessary, we may assume that
  $a \in \F_q[\![t]\!]$.  As $\F_q \subseteq F$ is the set of roots of
  $X^q - X$ in~$F$, the set $\F_q$ is mapped to itself by any
  automorphism of~$F$.  Moreover, the valuation map $v$ on $F$ can be
  defined in purely algebraic terms and is thus preserved by every
  automorphism of~$F$.

  Write $a = a_0 + \sum_{i=1}^\infty a_i t^i$ and consider
  $\alpha \in \St_{\Aut(F)}(a)$.  Then $a_0^{\, \alpha} \in \F_q$ and
  $v(a- a_0^{\, \alpha}) = v((a-a_0)^\alpha) = v(a- a_0) > 0$ gives
  $ a_0^{\, \alpha} = a_0$.  Replacing $a$ by $a-a_0$, we may assume
  that $v(a)>0$.  Now, the local field $\F_p(\!(a)\!)$ is a subfield
  of~$\F_q(\!(t)\!)$.  Moreover, the degree of $\F_q(\!(t)\!)$ over
  $\F_p(\!(a)\!)$ is the product of the ramification index $v(a)$ and
  the residue class degree $\log_p(q)$.  In particular, the degree of
  $\F_q(\!(t)\!)$ over $\F_p(\!(a)\!)$ is finite.  This implies that
  $\alpha$ is one of finitely many automorphisms of $\F_q(\!(t)\!)$
  that fix the subfield $\F_p(\!(a)\!)$ elementwise.
\end{proof}

Proofs and references for the following lemma and proposition were
kindly communicated to us by Benoit Loisel.

\begin{lem}\label{lem:benoit}
  Let $G$ be a hereditarily just infinite profinite group of split Lie
  type, with $G \le_\mathrm{o} \mathsf{G}(F) \le \GL_n(F)$ as above.
  For every open subgroup $V \le_\mathrm{o} G$, the normaliser
  $\mathrm{N}_{\mathsf{G}(F)}(V)$ is compact.
\end{lem}

\begin{proof}
  Consider the geometric realisation $X=X(\mathsf{G},F)$ of the
  Bruhat-Tits building of $(\mathsf{G},F)$.  Then, the set $Y=X^V$ of
  points of $X$ fixed by $V$ is non-empty because $V$ is compact and,
  by \cite[Lem.~2.2.9]{Lo19}, it is bounded in the metric space $X$.

  The normaliser $N = \mathrm{N}_{\mathsf{G}(F) }(V)$ stabilises $Y$
  set-wise.  Thus, by the Bruhat--Tits fixed point theorem
  \cite[Thm~11.23]{AbBr08}, $N$ fixes a point $y \in Y$ and is
  contained in the compact group
  $\St_{\mathsf{G}(F)}(y) \le \mathsf{G}(F)$.  Finally,
  $V \subseteq N$ implies that $N$ is an open, whence a closed
  subgroup.  It follows that $N$ is compact.
\end{proof}
 
\begin{prop}\label{prop:benoit}
  Let $G$ be a hereditarily just infinite profinite group of split Lie
  type, with $G \le_\mathrm{o} \mathsf{G}(F) \le \GL_n(F)$ as above.
  For every open subgroup $V \le_\mathrm{o} G$, the groups
  $\mathcal{A} = (\mathsf{Aut}(\mathsf{G}))(F)$ and
  $\dot V = \Inn(V) \cong V$ can naturally be regarded as subgroups
  of~$\Aut(\mathsf{G}(F))$; they satisfy
  \[
    \lvert \mathrm{N}_{\mathcal{A}}(\dot V) : \dot V \rvert <\infty.
  \]
\end{prop}

\begin{proof}
  We recall in the following proof of Theorem~\ref{thm:autorbthin}
  that $V$ is, as $G$, a hereditarily just infinite profinite group of
  split Lie type, and we explain how $\mathcal{A}$ and $\dot V$ can be
  regarded as subgroups of~$\Aut(\mathsf{G}(F))$.  From
  \cite[expos\'{e} XXIV, Thm.~1.3]{SGA3} -- or see
  \cite[Ch.~23\,e]{Mi17} -- we deduce that
  \[
    \mathcal{A} = \mathrm{Dyn}(\mathsf{G}) \ltimes
    (\mathsf{Inn}(\mathsf{G}))(F),
  \]
  where $\mathrm{Dyn}(\mathsf{G})$ denotes the finite group of
  automorphisms of the Dynkin diagram of~$\mathsf{G}$ (with respect to
  some choice of a split maximal torus and some choice of a base for
  the associated root system).  Thus it suffices to prove that
  $\dot V$ has finite index in
  $\mathrm{N}_{(\mathsf{Inn}(\mathsf{G}))(F)}(\dot V)$.  This follows
  from Lemma~\ref{lem:benoit}.
\end{proof}

\begin{proof}[Proof of Theorem~\ref{thm:autorbthin}]
  We recalled at the beginning of the section that $G$ is hereditarily
  just infinite.  From \cite[Thm.~3.1]{BaLa04} we see that $Q(G,2)=1$
  and we are to show that $G$ is $2$-$\Aut$-orbit thin, that is we
  want to prove that for random elements $x,y \in G$ and
  $V = \langle x, y\rangle$, almost surely
  \begin{equation}\label{eq:AOT_simple}
    \mu_G( \{ y.\varphi \mid \varphi \in \St_{\Aut(V)}(x) \}) = 0.
  \end{equation}
  The assertion holds trivially when $V$ is of infinite index in $G$;
  in the following we suppose that $V \le_\mathrm{o} G$ (which is
  almost surely the case).  By \cite[Cor.~0.3]{Pi98} the group
  \[
    \mathcal{H} = \Aut(F) \ltimes (\mathsf{Aut}(\mathsf{G}))(F)
  \]
  is naturally isomorphic to the group $\mathsf{Aut}(\mathsf{G}(F))$
  of automorphisms of $\mathsf{G}(F)$.  Again by
  \cite[Cor.~0.3]{Pi98}, the group $\Aut(V)$ embeds naturally into
  $\mathsf{Aut}(\mathsf{G}(F)) \cong \mathcal{H}$ and $\Aut(V)$ can be
  identified with
  $\mathrm{N}_\mathcal{H}(V) \le_\mathrm{c} \mathcal{H}$.

  We intend to apply Lemma~\ref{lem:finindex} and, for this purpose, we
  distinguish two cases.

  \medskip

  \noindent
  \textsl{Case 1:} $V$ is $\Aut(F)$-invariant. Set
  $\mathcal{A} = (\mathsf{Aut}(\mathsf{G}))(F) \le \mathcal{H}$.  
  Write $\dot V = \Inn(V) \le \Aut(V)$ and consider the stabiliser
  $L = \St_{\Aut(V)}(x)$ of $x$ in $\Aut(V)$.  By
  Lemma~\ref{lem:finindex}, it suffices to show that
  $\lvert L \dot V : \dot V \rvert$ is finite.

  Proposition~\ref{prop:benoit} shows that
  $\lvert \mathrm{N}_\mathcal{A}(\dot V) : \dot V \rvert$ is
  finite. Moreover, observing that
  \[
    \lvert L \dot V : \dot V\rvert \le \lvert L
    \mathrm{N}_\mathcal{A}(\dot V) : \dot V \rvert = \lvert L
    \mathrm{N}_\mathcal{A}(\dot V) : \mathrm{N}_\mathcal{A}(\dot V)
    \rvert \cdot \lvert \mathrm{N}_\mathcal{A}(\dot V) : \dot V
    \rvert,
  \]
  we see that it suffices to show that
  $\lvert L \mathrm{N}_\mathcal{A}(\dot V) :
  \mathrm{N}_\mathcal{A}(\dot V) \rvert < \infty$.
  
  Since $V$ is $\Aut(F)$-invariant, we see that
  $\Aut(V) = \Aut(F) \ltimes \mathrm{N}_\mathcal{A}(\dot V)$.  We
  claim that
  \[
    \mathcal{X} = \{ \alpha \in \Aut(F) \mid \exists \gamma \in \mathcal{A}:\
    \alpha \gamma \in L \}
  \]
  is finite.  If $\mathrm{char}(F) = 0$, then $\Aut(F)$ and a fortiori
  $\mathcal{X}$ is finite.  Now suppose that $\mathrm{char}(F) > 0$
  and write $F=\mathbb{F}_q(\!(t)\!)$. By Lemma~\ref{lem:char_poly},
  we may assume that the characteristic polynomial $\chi_x \in F[X]$
  does not lie in~$\F_q[X]$, as this excludes only finitely many
  polynomials of the prescribed degree~$n$.  Every element of $L$ has
  the form $\alpha \gamma$, where $\alpha \in \Aut(\F_q(\!(t)\!)\;\!\!)$ and
  $\gamma \in \mathrm{N}_\mathcal{A}(\dot V)$, and elements of $L$ fix
  $x$, hence $\chi_x$ by definition.  Since the image of
  $\mathsf{G}(F)$ in $\mathcal{A} = \mathsf{Aut}(\mathsf{G})(F)$ under
  the adjoint action has finite index (see the proof of
  Proposition~\ref{prop:benoit}) and since conjugation
  preserves~$\chi_x$, the $\mathcal{A}$-orbit of $\chi_x$ is finite.
  Since $\chi_x \not\in \F_q[X]$, Lemma~\ref{lem:stab_field_aut}
  implies that $\mathcal{X}$ is finite.

  Our assumption $\Aut(F) \le \Aut(V)$ implies that
  $\gamma \in \mathrm{N}_\mathcal{A}(\dot V)$ for every
  $\alpha\gamma \in L$.  Therefore
  $\alpha \gamma \mathrm{N}_\mathcal{A}(\dot V) = \alpha
  \mathrm{N}_\mathcal{A}(\dot V)$ and
  $\vert L \mathrm{N}_\mathcal{A}(\dot V) :
  \mathrm{N}_\mathcal{A}(\dot V) \vert \le \vert X \vert <\infty$, as
  required.

  \medskip

  \noindent
  \textsl{Case 2:} $V$ is not $\Aut(F)$-invariant.  By our
  assumptions, $\mathsf{G}$ is split and hence $\Z$-defined;
  see \cite[Prop.~1.3]{Co15}.  This yields:
  \begin{enumerate}
  \item[$\circ$] the group $G$ is $\Aut(F)$-invariant;
  \item[$\circ$] the compact open subgroup $V$ of $G$ contains an
    $\Aut(F)$-invariant subgroup $W$, e.g.\ a sufficiently small
    principal congruence subgroup $W = \mathsf{G}^i(F)$ with respect
    to some power $\mathfrak{m}^i$ of the maximal ideal $\mathfrak{m}$
    of the ring of integers $\mathcal{O}$ of~$F$; see
    \cite[Chap.~13]{DDMS}.
  \end{enumerate}
  We recall that, by \cite[Cor.~0.3]{Pi98}, each automorphism
  $\varphi$ of $V$ extends uniquely to an element
  $\widetilde{\varphi}$ of
  $\mathcal{H} = \Aut(F) \ltimes (\mathsf{Aut}(\mathsf{G}))(F)$, and
  similarly for the situations where $G$ or $W$ replaces~$V$.  Also in
  these cases we employ the same notation.

  Denote by $\mu$ the Haar measure on $\mathsf{G}(F)$ with $\mu(G)=1$
  so that the restriction of $\mu$ to $G$ is the normalised Haar
  measure~$\mu_G$.  Setting
  \[
    \mathcal{K}  = \{\widetilde{\varphi} \mid \varphi \in \Aut(V)\
    \text{such that } x.\widetilde{\varphi} = x\} \le \mathcal{H},
  \]
  we need to show that
  \begin{equation}\label{eq:reduction}
    \mu(y.\mathcal{K}) =0 \quad \text{almost surely.} 
  \end{equation}
  In order to make applicable our considerations from Case~1, we bound the
  measure in \eqref{eq:reduction} using the $\Aut(F)$-invariant
  subgroup $W$ and its automorphisms.  We set
  \[
    \mathcal{M} = \{\widetilde{\psi} \mid \psi \in \Aut(W)\ \text{such
      that } x.\widetilde{\psi} = x\ \text{and } V \widetilde{\psi} =
    V \} \le \mathcal{K}.
  \]
  From $W \le_\mathrm{o} V$ we see that the set-wise stabiliser
  $\Aut(V)_W = \{ \varphi \in \Aut(V) \mid W \varphi = W \}$ is open
  in $\Aut(V)$. Hence there are finitely many coset representatives
  $\widetilde{\lambda}_1,\ldots,\widetilde{\lambda}_r$ for
  $\mathcal{K}$ modulo $\mathcal{M}$ so that
  \begin{equation}\label{eq:triang}
    \mu(y.\mathcal{K})  \le  \sum_{i=1}^r \mu( y.\mathcal{M}
    \widetilde{\lambda}_i )
    \le \mu(y.\mathcal{M}) \cdot \underbrace{r \cdot  \max_{1 \le i
        \le r}  \mu(G \widetilde{\lambda}_i)}_{< \infty}. 
  \end{equation}

  In order to control the right-hand side of \eqref{eq:triang} we set
  \[
    \Aut(W)^{\{V\}} = \{\psi \in \Aut(W) \mid V\widetilde{\psi} = V
    \} \hookrightarrow \Aut(V)
  \]
  and, using
  $W \cong \dot W \defeq \mathrm{Inn}(W) \le \Aut(W)^{\{V\}} \hookrightarrow
  \Aut(V)$, we define
  \[
    L = \{ \psi \in \Aut(W)^{\{V\}} \mid x.\widetilde{\psi} =x \} \le
    \Aut(W)^{\{V\}}.
  \]
  Note that $L$ normalizes $\dot W$ and that the first term on the
  right-hand side of~\eqref{eq:triang} is equal to
  $\mu(\{ y.\widetilde{\psi} \mid \psi \in L\})$.

  Let $B = L \dot W \le \Aut(W)^{\{V\}}$.  From $x\neq 1$ we see that
  $\mathrm{C}_W(x)$ is not open in~$W$, for otherwise
  $\mathrm{Z}(\mathrm{C}_W(x))$ would be a non-trivial closed normal
  subgroup of the just infinite group $\mathrm{C}_W(x)$ and $G$ would
  be virtually procyclic; compare with the proof of
  Corollary~\ref{cor:aot_finout}.  As $\dot W \cap L$ corresponds to
  $\mathrm{C}_W(x)$, this yields
  \begin{equation}\label{eq:dagger}
    \vert B:L \vert = \vert \dot W L :L \vert = \vert W: \mathrm{C}_W(x) \vert = \infty.  
  \end{equation}
  We choose a filtration $V=V_1\ge V_2 \ge \ldots$ of compact open
  subgroups with trivial intersection $\bigcap_{i \in \N} V_i =1$ and
  consider the induced filtration
  $\Aut(W)^{\{V\}}= A_1 \ge A_2\ge \ldots$ given by
  \[
    A_i = \mathrm{C}_{\Aut(W)^{\{V\}}}(V/V_i) \trianglelefteq_{\mathrm{o}}
    \Aut(W)^{\{V\}}, \quad i \in \N,
  \]
  which satisfies $\bigcap_{i \in \N} A_i =1$; compare with the
  discussion opening Section~\ref{sec:autorbthin}.

  For each $i \in \N$, we set $\dot W_i = \dot W \cap A_i$ and write
  $W_i$ for the corresponding subgroup of~$W$.  We put
  $B_i = B \cap A_i \trianglelefteq_\mathrm{o} B$ and observe that
  $\dot W_i\le B_i$.  Furthermore, we fix a set of representatives
  $T_i$ for $B_i$ in $LB_i$ and see that
  $\vert T_i \vert = \vert LB_i : B_i \vert \le \vert B: B_i \vert <
  \infty $.  Using an argument similar to the one that appears in the
  proof of Lemma~\ref{lem:finindex} and using
  $\vert B : \dot W_i \vert \ge \vert B:B_i\vert$, we obtain
  \begin{align*}
    \mu(\{ y.\widetilde{\psi} \mid \psi \in L \}) %
    & \le \mu(\{
      y.\widetilde{\psi} \mid \psi \in L B_i \}) \\
    & \le \sum_{\tau \in T_i}
      \mu \bigl( (y.\widetilde{\tau})V_i \bigr) \\
    & = \vert L B_i:B_i \vert \cdot
      \frac{1}{\vert V:V_i\vert} \cdot \mu(V) \\
    & = \vert LB_i : B_i
      \vert \cdot \underbrace{\frac{\vert B : \dot W \vert}{\vert B :
      \dot W_i \vert}}_{= \vert  W :  W_i \vert^{-1}} \cdot \underbrace{\frac{\vert
      W:W_i \vert}{\vert V:V_i \vert}}_{\le \frac{\vert W:W\cap V_i
      \vert}{\vert V:V_i \vert}\le 1} \cdot \, \mu(V) \\
    & \le
      \underbrace{\frac{\vert LB_i :B_i \vert}{\vert B:B_i \vert}}_{=\vert
      B:LB_i \vert^{-1}} \cdot \vert B : \dot W \vert \cdot \mu(V).
  \end{align*} 

  Finally, since $W \le_{\mathrm{o}} G$ is $\Aut(F)$-invariant, we
  have $\vert B : \dot W \vert = \lvert L \dot W : \dot W \rvert < \infty$ from Case~1.
  This yields
  \begin{equation} \label{equ:BLBi-bound}
    \mu(\{y.\widetilde{\psi} \mid \psi \in L \}) \le \frac{1}{\vert
      B:LB_i \vert} \cdot \underbrace{\lvert B : \dot W \rvert \,
      \mu(V)}_{<\infty}.
  \end{equation}
  The first factor on the right-hand side of \eqref{equ:BLBi-bound}
  tends to $0$ as $i$ tends to infinity, because
  $\vert B:L \vert = \infty$ from \eqref{eq:dagger} and
  $\bigcap_{i \in \N} B_i =1$.  Hence
  $\mu(\{y.\widetilde{\psi} \mid \psi \in L\}) =0$ and
  \eqref{eq:reduction} follows from \eqref{eq:triang}.
\end{proof}


\section{Lower rank and probabilistic virtual rank}
\label{sec:lr_pvr}

Let $G$ be a profinite group of finite lower rank.  In view of the
inequality~\eqref{eq:lr_pvr}, it is natural to look for criteria to
distinguish between the two possibilities $\lr(G) = \pvr(G)$ and
$\lr(G) < \pvr(G)$.  The simplest example of a group $G$ with
$\lr(G) < \pvr(G)$ is the procyclic group $G =\widehat{\Z}$:
clearly, $\lr(\widehat{\Z}) = 1$ and
$\pvr(\widehat{\Z})=2$, by~\cite[Sec.~5]{Ma96}.  Next, we
provide some non-procyclic and even non-(virtually abelian)
examples of such groups.
 
\begin{ex} \label{ex:virt_cycl} As in
  Example~\ref{ex:virt-procyc-AOT}, let $p$ be a prime, and let
  $m \in \N$ be such that $m \ge 2$ and $\Z_p$ contains a primitive
  $m$th root of unity, $\zeta$ say.  We consider the $p$-adic analytic
  group
  $G = \langle z \rangle \ltimes A \cong C_m \ltimes \Z_p^{\, d}$,
  where $d \in \N$ and $z$ acts diagonally on $A \cong \Z_p^{\, d}$ by
  way of multiplication by~$\zeta$, and we claim that
  $\lr(G) < \pvr(G)$.

  \smallskip
  
  Clearly, $G$ has lower rank $\lr(G)= d$.  Furthermore, with
  probability at least $1/m^d$ a random $d$-tuple in $G$ takes the
  form $(z y_1, y_2 ,\ldots, y_d)$, with $y_i\in A$ for
  $1 \le i \le d$.  We observe that in this situation $z y_1$ has
  finite order~$m$, so that
  $\langle zy_1, y_2, \ldots, y_d \rangle \cap A = \langle y_2,
  \ldots, y_d \rangle$ is an abelian $p$-adic analytic group of
  dimension at most $d-1$.  This implies that
  $\langle zy_1, y_2, \ldots, y_d \rangle$ cannot be open in~$G$,
  hence $Q(G,d) < 1$ and $\pvr(G) \ge d+1 > \lr(G)$.  It is possible
  to work out the precise value of $\pvr(G)$; for instance, if $m$ is
  prime, a straightforward case distinction modulo $A$ yields that
  $\pvr(G) = d+1$; compare with the
  observation~\eqref{equ:gen-open-alm-surely} in
  Example~\ref{ex:free-ab-k-AOT}.
\end{ex}

\begin{ex} \label{ex:virt-GL2} Let $p \ge 3$ be a prime, and let
  $d \in \N$ with $d \ge 2$.  We consider the $p$-adic analytic group
  $G = \langle \sigma\rangle \ltimes N \cong C_2 \ltimes
  \GL_2(\Z_p)^d$, where $\sigma$ acts diagonally on
  $N \cong \GL_2(\Z_p)^d$ by way of the involution
  $A \mapsto (A^{-1})^{\mathrm{tr}}$ of $\GL_2(\Z_p)$, and we claim
  that $\lr(G) < \pvr(G)$.

  \smallskip
   
  By \cite[Prop.~4.1]{LuMa87}, the lower rank $\lr(G)$ equals
  $\mathrm{d}(\mathcal{L})$, the minimal number of generators of the
  $\Q_p$-Lie algebra $\mathcal{L} = \mathcal{L}_{\Q_p}(G)$ associated
  to~$G$.  We observe that
  $\mathcal{L} \cong \mathfrak{gl}_2(\Q_p)^d \cong \Q_p^{\, d} \oplus
  \mathfrak{sl}_2(\Q_p)^d$ so that \cite[Lem.~10]{Sato} yields
  $\lr(G) = \mathrm{d}(\mathcal{L}) = d$.  The determinant maps
  $\GL_2(\Z_p)$ onto
  $\Z_p^{\, \times} \cong C_{p-1} \times (1 + p \Z_p)$, and the group
  of $1$-units $1 + p\Z_p$ is isomorphic to the procyclic
  group~$\Z_p$.  Thus $G$ projects onto $C_2 \ltimes \Z_p^d$, and
  Example~\ref{ex:virt_cycl} and Lemma~\ref{lem:quotient} show that
  $\pvr(G) \ge d+1 > \lr(G)$.
\end{ex}

Currently, we have no examples of pro-$p$ groups $G$ such that
$\lr(G) < \pvr(G) < \infty$.  Similarly, we do not know any
torsion-free profinite groups $G$ with this property.  It would be
interesting to fill these gaps, if possible.

For later use, we record separately the following elementary lemma.
 
\begin{lem} \label{lem:pvr-2-for-metacyclic-groups}
  Suppose that $G$ is a metacyclic profinite group with
  $N \trianglelefteq_\mathrm{o} G$ such that $G/N \cong C_q$ is cyclic
  of prime order~$q$ and $N$ satisfies one of the following conditions
  \begin{enumerate}
  \item[$\circ$] $N \cong \Z_p$ is an infinite procyclic pro-$p$
    group, for a prime~$p$;
  \item[$\circ$] $N = \prod_{p \in P} N_p$, with finite cyclic Sylow
    pro-$p$ subgroups~$N_p \ne 1$, for an infinite set $P$ of primes
    such that $\sum_{p \in P} p^{-1} < \infty$.
  \end{enumerate}
  Suppose that $G/N$ acts faithfully on~$N$, respectively, on each
  Sylow subgroup $N_p$, $p \in P$.

  Then $\lr(G) =1$ and $\pvr(G) = 2$.
\end{lem}

\begin{proof}
  Clearly, $G$ has lower rank $\lr(G) = 1$ and it suffices to show
  that $\pvr(G)=2$.

  Suppose first that $N \cong \Z_p$, for a prime~$p$.  If $q \ne p$,
  the Schur--Zassenhaus Theorem (see~\cite[9.1.2]{Ro}) shows that
  $G \cong C_q \ltimes \Z_p$.  If $q=p$ then a direct analysis shows
  that $G \cong C_2 \ltimes \Z_2$.  In any case,
  Example~\ref{ex:virt_cycl} and the final comment therein imply that
  $\pvr(G)=2$.

  Next suppose that $N = \prod_{p \in P} N_p$, with $N_p \ne 1$ finite
  cyclic, for an infinite set $P$ of primes, and set $N_q = 1$ if
  $q \not\in P$.  Lemma~\ref{lem:fin_norm} yields
  $\pvr(G) = \pvr(G/N_q)$; hence, there is no harm in assuming that
  $q \not \in P$, and the Schur--Zassenhaus Theorem shows that
  $G \cong C_q \ltimes \prod_{p \in P} N_p$.  Furthermore, we see that
  $[G,N_p] = N_p$ for each $p \in P$.  By an argument very similar to
  the one in Example~\ref{ex:virt_cycl} we deduce that
  $\pvr(G) \ge 2$.  Since $\sum_{p \in P} p^{-1} < \infty$, the
  Borel--Cantelli Lemma shows that $\pvr(N) = 1$ and a case
  distinction modulo $N$, as in Example~\ref{ex:virt_cycl}, gives
  $\pvr(G)=2$.
\end{proof}

Next we work toward a proof of Theorem~\ref{thm:uniform_lr_pvr},
part~(1).  We recall that every uniformly powerful pro-$p$ group $G$
gives rise to a powerful $\Z_p$-Lie lattice $L(G)$ via the logarithm
map, which provides a homeomorphism $\log \colon G \to L(G)$; compare
with~\cite[Sec.~4]{DDMS}.  Furthermore, we have
$L(G) \cong \Z_p^{\, d}$ as an additive group, where $d = \dim(G)$ is
the analytic dimension of~$G$, and
$\mathcal{L}(G) \cong \Q_p \otimes_{\Z_p} L(G)$ is isomorphic to
$\Q_p^{\,d}$ as a $\Q_p$-vector space.  We regard $L(G)$ as a
sublattice of $\mathcal{L}(G)$.

\begin{lem}\label{lem:unif_op}
  Let $G$ be a uniform pro-$p$ group and let
  $H = \langle h_1, \ldots, h_r \rangle \le_\mathrm{c} G$ be a
  finitely generated subgroup.  Then $H$ is open in $G$ if and only if
  $\log(h_1), \ldots, \log(h_r)$ generate the $\Q_p$-Lie algebra
  $\mathcal{L}(G)$.
\end{lem}

\begin{proof}
  Every powerful subgroup $U$ of $G$ is uniformly powerful and the Lie
  lattice $L(U)$ may be identified with the image $\log(U)$ of $U$
  under the map $\log \colon G \to L(G)$.  The group $H$ contains an
  open subgroup $\widetilde{H} \le_\mathrm{o} H$ that is powerful and
  thus
  $\mathcal{L}(H) = \mathcal{L}(\widetilde{H}) = \Q_p \otimes_{\Z_p}
  L(\widetilde{H})$ can be regarded as a Lie subalgebra of $\mathcal{L}(G)$.
  
  Moreover, there is $m \in \N$ such that $H^{p^m} \le \widetilde{H}$,
  and thus $h_i^{\, p^m} \in \widetilde{H}$ for $1 \le i \le r$.
  Since $p$-powering in $G$ corresponds to multiplication by $p$ in
  $L$ (see \cite[Lem.~4.14]{DDMS}), the $\Q_p$-Lie subalgebras of
  $\mathcal{L}(G)$ generated by $\log(h_1), \ldots, \log(h_r)$ and by
  $\log(h_1^{\, p^m}) = p^m \log(h_1), \ldots, \log(h_r^{\, p^m}) =
  p^m \log(h_r)$ are the same.  In particular, if
  $\log(h_1), \ldots, \log(h_r)$ generate $\mathcal{L}(G)$, then so do
  $\log(h_1^{\, p^m}), \ldots, \log(h_r^{\, p^m}) \in
  \log(\widetilde{H})$ and
  $\mathcal{L}(H) = \mathcal{L}(\widetilde{H}) = \mathcal{L}(G)$ implies
  $\dim H = \dim G$, hence $H \le_\mathrm{o} G$.

  Conversely, suppose that $\log(h_1), \ldots, \log(h_r)$ do not
  generate $\mathcal{L}(G)$ and are thus contained in a proper Lie
  subalgebra $\mathcal{M}$, say.  Then $\mathcal{M}$ contains a
  powerful $\Z_p$-Lie sublattice $M$ such that
  $\mathcal{M} = \Q_p \otimes_{\Z_p} M$.  Moreover, $M = \log(K)$ for
  a powerful subgroup $K \le_\mathrm{c} G$, and we may take $K$ to be
  isolated in~$G$; see \cite[Sec.~9.4]{DDMS}.  From
  $\log(h_i) \in \mathcal{M} \cap L(G)$ we deduce $h_i \in K$ for
  $1 \le i \le r$.  This implies $H \le K$, and $\dim K = \dim_{\Q_p}
  \mathcal{M} < \dim_{\Q_p} \mathcal{L}(G) = \dim G$ shows that $H$ is not
  open in $G$.
\end{proof}  

\begin{proof}[Proof of Theorem~\ref{thm:uniform_lr_pvr}, part (1)]
 Let $G \le_\mathrm{o} P$ be an open subgroup of a finitely
  generated powerful pro-$p$ group~$P$.  Then \eqref{eq:lr_pvr} and
  Lemma~\ref{lem:opensub} show that
  \[
    \lr(P) = \lr(G) \le \pvr(G) \le
    \pvr(P).
  \]
  Thus it suffices to consider the case that $G$ itself is powerful.
  In this situation the torsion elements of $G$ form a finite normal
  subgroup~$T$.  The Lie algebras associated to $G$ and $G/T$ are
  canonically isomorphic, and furthermore $\pvr(G) = \pvr(G/T)$ and
  $\lr(G) = \lr(G/T)$; compare with Lemma~\ref{lem:fin_norm}.  Thus we
  may assume without loss of generality that $T=1$ so that $G$ is
  uniformly powerful, and furthermore there is no harm in assuming
  that $G \ne 1$.

  The group $G$ gives rise to a powerful $\Z_p$-Lie lattice $L(G)$,
  and $\log \colon G \to L(G)$ provides a homeomorphism.  Furthermore,
  we have $L(G) \cong \Z_p^{\, d}$ as an additive group, for
  $d = \dim G \ge 1$.  We set $r = \lr(G)$ and
  $\mathcal{L} = \mathcal{L}_{\Q_p}(G) = \Q_p \otimes_{\Z_p} L(G)$, and we
  recall that \cite[Prop.~4.1]{LuMa87} already shows that
  $r = \mathrm{d}(\mathcal{L})$.  In view of \eqref{eq:lr_pvr} it remains to
  prove that $\pvr(G) \le r$, equivalently $Q(G,r)=1$.

  Suppose that $H=\langle h_1,\ldots,h_r\rangle$ is an $r$-generated
  subgroup of~$G$, and put $y_i = \log(h_i) \in \mathcal{L}$ for
  $1 \le i \le r$.  Lemma~\ref{lem:unif_op} shows that $H$ is open in
  $G$ if and only if $\boldsymbol{y} = (y_1, \ldots, y_r)$ is a
  generating system for~$\mathcal{L}$.  We observe that the Haar
  measure $\mu_G$ on $G$ can be pinned down by the measures
  $\mu_G(U) = \lvert G : U \rvert^{-1}$ of its powerful open subgroups
  $U$, whose cosets form a base for the topology.  The map
  $\log \colon G \to L(G)$ induces an index-preserving correspondence
  between powerful open subgroups of $G$ and powerful open Lie
  sublattices of~$L(G)$.  Consequently, the push-forward
  $\log_*(\mu_G)$ of the Haar measure $\mu_G$ coincides with the
  restriction of the (additive) Haar measure $\mu_\mathcal{L}$ on the
  $\Q_p$-Lie algebra~$\mathcal{L}$ with the normalisation
  $\mu_\mathcal{L}(L(G)) = 1$.

  Thus it suffices to show that a random $r$-tuple
  $\boldsymbol{y} = (y_1, \ldots, y_r)$ in $L(G)$ almost surely
  constitutes a generating system for the Lie algebra~$\mathcal{L}$.
  Inductively we define
  \begin{align*}
    S_1 & = S_1(\boldsymbol{y}) = \{y_1, \ldots, y_r \} \quad \text{and} \\
    S_i & = S_i(\boldsymbol{y}) = S_{i-1}(\boldsymbol{y}) \cup \{ [z, \tilde z]_{\mathrm{Lie}} \mid z,
          \tilde z \in S_{i-1}(\boldsymbol{y}) \} \quad \text{for $i \ge 2$.}
  \end{align*}
  Furthermore, we denote by $W_i$ the $\Q_p$-vector subspace of
  $\mathcal{L} \cong \Q_p^{\, d}$ generated by~$S_i$, for $i \in \N$.  The
  ascending chain $W_1 \subseteq W_2 \subseteq \ldots$ stabilises as
  soon as a subspace $W_m$ is reached that is closed under taking Lie
  brackets and, by keeping track of $\dim_{\Q_p}(W_m)$, we see that
  this happens after at most $d-1$ steps.  We conclude that
  $y_1, \ldots, y_r$ generate the Lie algebra $\mathcal{L}$ if and only if
  $W_d = \mathcal{L}$.

  In the free $\Q_p$-Lie algebra $\mathcal{F}$ on $Y_1, \ldots, Y_r$
  we form a list of $t = t(d,r) \le 2^{(1+2^{d-2})} r^{(2^{d-1})}$ Lie
  words $w_\tau$, $\tau \in \{1,\ldots, t\}$, such that, for each
  $r$-tuple $\boldsymbol{y} = (y_1,\ldots,y_r)$ in $\mathcal{L}$ as above, we
  have
  \[
    S_d(\boldsymbol{y}) = \{ w_\tau(\boldsymbol{y}) \mid 1 \le \tau \le t \},
  \]
  where $w_\tau(\boldsymbol{y})$ denotes the image of $w_\tau$ under the
  Lie algebra homomorphism $\mathcal{F} \to \mathcal{L}$ induced by
  $Y_i \mapsto y_i$ for $1 \le i \le r$.
  
  Furthermore, we fix a $\Z_p$-Basis for the lattice $L(G)$ and obtain
  an explicit vector space isomorphism
  $\xi \colon \mathcal{L} \to \Q_p^{\,d}$, which maps Lie algebra elements
  to the coordinate tuples with respect to the chosen basis.  To each
  $r$-tuple $\boldsymbol{y}= (y_1, \ldots, y_r)$ in~$L(G)$, we associate a
  $t\times d$ matrix $M(\boldsymbol{y})$ with rows corresponding to
  $\xi(w_\tau(\boldsymbol{y})) \in \Z_p^{\, d}$,
  $\tau \in \{1,\ldots,t\}$.  Our discussion shows that $\boldsymbol{y}$
  fails to be a generating system for the Lie algebra $\mathcal{L}$ if and
  only if the $\Q_p$-rank of $M(\boldsymbol{y})$ is less than~$d$.  The
  latter condition is equivalent to the assertion that $M(\boldsymbol{y})$
  belongs to the algebraic subset $\mathcal{V}$ of
  $\mathrm{Mat}_{t,d} \cong \mathbb{A}^{td}$ consisting of those
  matrices all of whose $d \times d$ minors vanish.  We note that
  $\mathcal{V}$ is proper; indeed, since $r = \mathrm{d}(\mathcal{L})$,
  there are generators $x_1,\ldots,x_r$ for the Lie algebra~$\mathcal{L}$,
  and $M(\boldsymbol{x}) \notin \mathcal{V}$ for
  $\boldsymbol{x} = (x_1,\ldots, x_r)$.  From~\cite[Lem.~2.5.1]{Ma91} we
  deduce that $\mu_{\mathcal{L}}(\mathcal{V}) = 0$ so that a random
  $r$-tuple $\boldsymbol{y}$ in $L(G)$ almost surely constitutes a
  generating system for~$\mathcal{L}$.
\end{proof}

Turning to more general $p$-adic analytic pro-$p$ groups, we remark
that, by \cite[Lem.~11]{MaSh96} and \cite[Thm.~3.19]{DDMS} (see also
\cite[Exerc.~4.10]{DDMS}), every $p$-adic analytic pro-$p$ group $G$
satisfies $\pvr(G)\le \dim(G)+2$.  Furthermore,
\cite[Prop.~4.1]{LuMa87}, shows that
$\lr(G) = \mathrm{d}(\mathcal{L}(G)) \le \dim(G)$.  This makes us wonder if
the gap $\pvr(G)-\lr(G)$ can be uniformly bounded.
Example~\ref{ex:virt_cycl} shows that, for $p=2$, the gap can be
greater than zero.

\begin{quest} \label{que:uniform-bound-pvr-lr}
  Let $p$ be a prime.  Does there exist a constant $c_p$ such that
  every $p$-adic analytic pro-$p$ group $G$ satisfies
  $\pvr(G)- \lr(G)\le c_p$?
\end{quest}

\section{Virtually abelian groups and groups with \\ probabilistic
  virtual rank one}
\label{sec:small_PVR}

In this section we prove Theorem~\ref{thm:pvr=1}, which characterises
profinite groups with probabilistic virtual rank one.  In passing, we
consider more generally virtually abelian profinite groups and we
obtain necessary conditions for lower rank and probabilistic virtual
rank to coincide; see Corollary~\ref{cor:virt-ab-lr-equals-pvr} and
Theorem~\ref{thm:prop_lr_pvr}.  The latter forms the basis for proving
part (2) of Theorem~\ref{thm:uniform_lr_pvr}.  For a profinite group
$G$ we write $\pi(G)= \{p\in \mathbb{P} \mid \text{$p$ divides
  $\lvert G\rvert$}\}$, where the order $\lvert G \rvert$ of $G$ is to
be read as a Steinitz number.  The next lemma is self-evident.

\begin{lem}
  A profinite group $G$ has $\lr(G) = 1$ if and only if $G$ is
  virtually procyclic.
\end{lem}

Every finitely generated abelian pro-$p$ group $A$ is $p$-adic
analytic, and we denote by $\dim(A)$ the analytic dimension of~$A$.
For instance, we have $\dim(\Z_p^{\, d}) = d$ for $d \in \N_0$.

\begin{lem}\label{lem:pi_kk} 
  Let $p$ be a prime, and let $d,k \in \N_0$.  Let $E \cong C_p^{\, d}$
  be an elementary abelian $p$-group of rank~$d$.  Then the probability
  \[
    \mathrm{Prob}(\textup{`$k$ random elements of $E$ form a generating
      set for $E$'} )
  \]
  equals
  \[
    \Pi_p(d,k) \defeq \prod_{j=0}^{d-1} \left( 1- p^{j-k} \right),
  \]
  where $\Pi_p(0,k) = 1$, $\Pi_p(1,k) = 1 - p^{-k}$ and, for
  $2 \le d \le k$,
  \[
    \Pi_p(d,k) = \left( 1- p^{-k+d-1} \right) \left(1 - \mu_{d,k}(p)
    \right) \quad \text{with} \quad p^{-k+d-2} \le \mu_{d,k}(p) \le
    2p^{-k+d-2}.
  \]
\end{lem}

\begin{proof}
  The first claim follows from a basic count of generating $k$-tuples
  for a $d$-dimensional vector space over the prime
  field~$\mathbb{F}_p$, or equivalently a count of rank-$d$ matrices
  over $\mathbb{F}_p$ of size $k \times d$.  The claims
  $\Pi_p(0,k) = 1$ and $\Pi_p(1,k) = 1 - p^{-k}$ are clear.

  Now suppose that $2 \le d \le k$.  We see that
  \[
    1 - \mu_{d,k}(p) = \Pi_p(d-1,k) = \left(1 - p^{-k+d-2} \right) \,
    \Pi_p(d-2,k) \le 1 - p^{-k+d-2}
  \]
  so that $p^{-k+d-2} \le \mu_{d,k}(p)$.  Moreover,
  \begin{multline*}
    1 - \mu_{d,k}(p) = \prod_{j=2}^d \left(1 - p^{-k+d-j} \right) > 1
    - \sum_{j=2}^\infty p^{-k+d-j} \\
    = 1 - p^{-k+d-2} \left( 1- p^{-1}
    \right)^{-1} \ge 1 - 2p^{-k+d-2}
  \end{multline*}
  shows that $\mu_{d,k}(p) < 2 p^{-k+d-2}$.
\end{proof}

\begin{thm}\label{thm:abelian_lr_equals_pvr}
  Let $A = \prod_{p \in \mathbb{P}} A_p$ be an abelian profinite
  group, written as a direct product of its Sylow subgroups, such that
  $\lr(A) < \infty$.  In particular, this gives
  $\mathrm{d}(A_p) \le \mathrm{d}(A) < \infty$ for all
  $p \in \mathbb{P}$.  Then the following hold.

  \smallskip
  
  \textup{(1)} The lower rank of $A$ is given by
  \[
    \lr(A) = r \defeq \max \{ r_1, r_2 \},
  \]
  where
  \begin{align*}
    r_1 & = \max \{ \lr(A_p) \mid p \in \mathbb{P} \}, \\
    r_2 & = \max \{ d \in \N_0 \mid \mathrm{d}(A_p) \ge d \text{ for
                    infinitely many } p \in \mathbb{P} \},
  \end{align*}
  and, incidentally, $\lr(A_p)$ equals the torsion-free rank of the
  $\Z_p$-module $A_p$, for each $p \in \mathbb{P}$.

  \smallskip

  \textup{(2)} For $\pvr(A) = \lr(A) = r$ to hold it is necessary and
  sufficient that
  \begin{equation} \label{equ:bound-and-convergence}
    \sum\limits_{\substack{p \in \mathbb{P}
        \textup{ s.t.} \\ \mathrm{d}(A_p) = r}} p^{-1} <
    \infty. \tag{$\dagger$}
  \end{equation}
\end{thm}

\begin{proof}
  (1) Since $A$ projects onto $A_p$ for every $p \in \mathbb{P}$, we
  obtain $\lr(A) \ge r_1$.  Again, by considering projections we
  observe that $\mathrm{d}(H) \ge r_2$ for every open
  subgroup~$H \le_\mathrm{o} A$, hence $\lr(A) \ge r_2$.  This already
  establishes $\lr(A) \ge r$.

  To show that $\lr(A) \le r$, it suffices to prove that $A$ has an
  open subgroup $B \le_\mathrm{o} A$ such that $\mathrm{d}(B) \le r$:
  indeed, since $B$ is abelian, we have
  $\mathrm{d}(H) \le \mathrm{d}(B)$ for every~$H \le_\mathrm{o} B$.
  We observe that each $B \le_\mathrm{o} A$, with decomposition
  $B = \prod_{p \in \mathbb{P}} B_p$ into Sylow subgroups
  $B_p = B \cap A_p \le_\mathrm{o} A_p$, satisfies
  $\mathrm{d}(B) = \max_{p \in \mathbb{P}} \mathrm{d}(B_p)$.  Since
  $\mathrm{d}(A_p) \le r_2 \le r$ for all but finitely many
  $p \in \mathbb{P}$, it suffices to produce, for each of the
  exceptional primes~$p$, an open subgroup $U \le_\mathrm{o} A_p$ such
  that $\mathrm{d}(U) \le r$.  Indeed, since $\lr(A_p)$ equals the
  torsion-free rank of the finitely generated $\Z_p$-module~$A_p$, we
  can write $A_p = T \times U$, where $T$ denotes the finite torsion
  subgroup of $A_p$ and its complement $U \le_\mathrm{o} A_p$
  satisfies $U \cong \Z_p^{\, s}$ with
  $\mathrm{d}(U) = s \le r_1 \le r$.

  \smallskip

  (2) Since $r = \lr(A) \le \pvr(A)$ by~\eqref{eq:lr_pvr}, we only
  need to show that $r \ge \pvr(A)$ is equivalent to the
  condition~\eqref{equ:bound-and-convergence}.

  We consider the subgroup $H = \langle x_1, \ldots, x_r \rangle$
  generated by $r$ random elements $x_1, \ldots, x_r$ of~$A$, with
  decomposition $H = \prod_{p \in \mathbb{P}} H_p$ into Sylow
  subgroups $H_p = H \cap A_p$.  The events `$H_p = A_p$',
  $p \in \mathbb{P}$, are independent, and the Borel--Cantelli Lemma
  implies that
  \begin{multline*}
    \mathrm{Prob}(\text{`$p \mid \lvert A : H \rvert$ for inf.\ many
      $p \in \mathbb{P}$'}) = \mathrm{Prob}(\text{`$A_p \ne H_p$ for
      inf.\ many $p \in \mathbb{P}$'}) \\
    =
  \begin{cases}
    0 & \text{if $\sum_{p \in \mathbb{P}}
      \mathrm{Prob}(\text{`$H_p \ne  A_p$'}) < \infty$,} \\
    1 & \text{otherwise.}
  \end{cases}
  \end{multline*}
  Using Lemma~\ref{lem:pi_kk} and the notation introduced therein, we
  deduce, for $p \in \mathbb{P}$, that
  \[
    \mathrm{Prob}(\text{`$H_p \ne A_p$'}) =
    \begin{cases}
      p^{-r} = p^{-r+ \mathrm{d}(A_p) -1} &  \text{if $1 = \mathrm{d}(A_p) \le r$.}\\
      p^{-r+ \mathrm{d}(A_p) -1} + \left(1 - p^{-r+ \mathrm{d}(A_p)
          -1} \right) \mu_{\mathrm{d}(A_p),r}(p) & \text{if
        $2 \le \mathrm{d}(A_p) \le r$.}
    \end{cases}
  \]
  The estimates for $\mu_{d,k}(p)$ in Lemma~\ref{lem:pi_kk} show that
  $\sum_{p \in \mathbb{P}} \mu_{\mathrm{d}(A_p),r}(p) < \infty$
  whenever $2 \le \mathrm{d}(A_p) \le r$. Similarly, we observe that
  \[
    \sum\limits_{\substack{p \in \mathbb{P} \textup{ s.t.}\\  \mathrm{d}(A_p) < r}}
    p^{-r+ \mathrm{d}(A_p) -1} < \infty
  \]
  and, since $r \ge r_2 \ge \mathrm{d}(A_p)$ for all but finitely
  many $p \in \mathbb{P}$, we conclude that
  \[
    \mathrm{Prob}(\text{`$\{ p \in \mathbb{P} \mid \text{$p$ divides
        $\lvert A : H \rvert$} \}$ is finite'})
    =
    \begin{cases}
      0 & \text{if $\sum\limits_{\substack{p \in \mathbb{P}
              \textup{ s.t.} \\ \mathrm{d}(A_p) = r}} p^{-1} < \infty$,} \\
      1 & \text{otherwise.}
    \end{cases}
  \]
  
  We conclude that $Q(A,r) = 0$ and consequently $\pvr(A) > r$ if the
  condition~\eqref{equ:bound-and-convergence} does not hold.  Now
  suppose that~\eqref{equ:bound-and-convergence} holds and,
  accordingly, that $H_p = A_p$ for all but finitely many primes~$p$,
  almost surely.  Part (1) of Theorem~\ref{thm:uniform_lr_pvr} shows
  that
  \[
    \mathrm{Prob}(\text{`$H_p$ is open in $A_p$'}) = 1
    \quad \text{for each of the finitely many remaining
      $p \in \mathbb{P}$.}
  \]
  Thus $Q(A,r) = 1$ and $r \ge \pvr(A)$.
\end{proof}

\begin{cor} \label{cor:virt-ab-lr-equals-pvr}
  Every virtually abelian profinite group $G$ such that
  $\lr(G) = \pvr(G) < \infty$, with Sylow pro-$p$ subgroups $S_p$ for
  $p \in \mathbb{P}$, satisfies
  \[
    \sum_{p \in \widetilde{\pi}(G)} p^{-1} < \infty, \qquad
    \text{where} \quad
    \widetilde{\pi}(G) = \{ p \in \mathbb{P} \mid \mathrm{d}(S_p) = \lr(G)
    \}.
  \]
\end{cor}

\begin{proof}
  Let $A \le_\mathrm{o} G$ be an open abelian subgroup and put
  $r = \lr(G)$.  From \eqref{eq:lr_pvr} and Lemma~\ref{lem:opensub} we
  see that $\lr(G) = \lr(A) \le \pvr(A) \le \pvr(G)$, hence
  $\lr(A) = \pvr(A) = r$.  The group $S_p$ is a subgroup and thus a
  Sylow pro-$p$ subgroup of $A$ for all but finitely many primes
  $p \in \mathbb{P}$.  Hence the claim follows from
  Theorem~\ref{thm:abelian_lr_equals_pvr}.
\end{proof}

We remark that Theorem~\ref{thm:abelian_lr_equals_pvr} does not fully
extend to virtually abelian groups: for instance, the group
$G = \langle z \rangle \ltimes A \cong C_2 \ltimes \Z_p$,
where $z$ acts on $A \cong \Z_p$ by way of multiplication by $-1$,
satisfies $\lr(G) = 1 < 2 = \pvr(G)=2$; see
Example~\ref{ex:virt_cycl}.

\medskip

Next we move toward establishing Theorem~\ref{thm:pvr=1} and a few
related results.  Let $E$ be a finite group, and let $A$ be a finitely
generated $\Z_p E$-module that is torsion-free as a $\Z_p$-module.
Then $V = \Q_p \otimes_{\Z_p} A$ is a $\Q_p E$-module with
$\dim_{\Q_p} V < \infty$, and the normalised Haar measure on the
abelian pro-$p$ group $A$ extends uniquely to a Haar measure on the
additive group~$V$.

For $k \in \N_0$ we denote by $Q_{\Z_p E}(A,k)$ the probability that
$k$ random elements in $A$ generate an open $\Z_p E$-submodule of~$A$.
The proof of the following lemma is straightforward.

\begin{lem}\label{lem:rand_simple}
  In the set-up provided above, finitely many elements
  $x_1,\ldots,x_k \in A$ generate an open subgroup
  $\langle x_1,\ldots, x_k \rangle \le_\mathrm{o} A$ if and only if
  $\Q_p\textup{-}\mathrm{span} \{ x_1,\ldots, x_k \} =V$.  Moreover,
  $Q_{\Z_p E}(A,k)$ equals the probability that $k$ random elements of
  $A \le V$ form a generating system for the $\Q_p E$-module $V$.
\end{lem}

The next proposition provides a useful tool for pinning down the
probabilistic virtual rank of virtually abelian pro-$p$ groups.

\begin{prop} \label{pro:after_tensor} Let $E$ be a finite group, and
  let $A$ be a finitely generated $\Z_pE$-module that is torsion-free
  as a $\Z_p$-module.  Suppose that the semisimple $\Q_p E$-module
  $V = \Q_p \otimes_{\Z_p} A$ decomposes as a direct sum
  $V = \oplus_{i=1}^n V_i$ with homogeneous components of the form
  $V_i \cong W_i^{\, \oplus m_i}$, where $W_1, \ldots, W_n$ are
  pairwise non-isomorphic simple $\Q_p E$-modules and
  $m_1, \ldots, m_n \in \N$ denote the corresponding multiplicities.

  Then the $\Z_pE$-module $A$ satisfies $Q_{\Z_p E}(A,m) = 1$ for
  $m = \max \{ m_1, \ldots, m_n \}$.
\end{prop}

\begin{proof}
  We argue by induction on~$n$.  First suppose that $n=1$ so that
  $V = V_1$ and $m = m_1$; for simplicity we write $W = W_1$.  We
  argue by induction on~$m$.  For $m=1$, any non-zero element
  generates the simple $\Q_p E$-module $W$ and consequently we obtain
  $Q_{\Q_p E}(A,1) =1$; compare with Lemma~\ref{lem:rand_simple}.

  Suppose now that $m\ge 2$.  We write $V = S_1 \oplus S_2$ with
  $S_1 \cong W^{\oplus m-1}$ and $S_2 \cong W$, and for
  $i \in \{1,2\}$ we denote by $\pi_i \colon V \to S_i$ the canonical
  projection associated with this decomposition.  Clearly,
  $B = B_1 \oplus B_2$ with $B_i = A \cap S_i$ for $i \in \{1,2\}$ is
  an open submodule of the $\Z_pE$-module~$A$, and we deduce:
  $Q_{\Q_p E}(A,m) = 1$ implies $Q_{\Q_p E}(B,m) = 1$; compare with
  Lemma~\ref{lem:opensub}.  We observe that
  $A \cong p^n A \le_\mathrm{o} B$ is an open submodule, for
  $p^n = \lvert A:B \rvert$.  This yields conversely:
  $Q_{\Q_p E}(B,m) = 1$ implies $Q_{\Q_p E}(A,m) = 1$.  Consequently,
  we may assume without loss of generality that $A=B$, i.e.,
  \begin{equation} \label{equ:A-A1-A2-passt}
    A = (A \cap S_1) \oplus (A \cap S_2).
  \end{equation}
  
  We consider the $\Q_p E$-submodule $U$ of $V$ that is generated by
  some random elements $x_1, \ldots, x_m \in A$.  Let $U_0$ denote the
  submodule of $U$ generated by $x_1, \ldots, x_{m-1}$.  Based
  upon~\eqref{equ:A-A1-A2-passt} we deduce inductively that
  $U_0 \pi_1 = S_1$ and $U_0 \pi_2 = S_2$ so that $U_0$ is a subdirect
  sum of $S_1 \oplus S_2$, almost surely.  Since $S_2 \cong W$ is
  simple, we conclude that in this situation either
  $U_0 \supseteq S_2$ and consequently $U = U_0 = V$, or
  $U_0 \cap S_2 = \{0\}$ and
  $U_0 \cong U_0 \pi_1 = S_1 \cong W^{\oplus m-1}$.  In the latter
  case $V/U_0 \cong W$ is simple and, almost surely $x_m \not\in U_0$
  so that $U = V$.  The claim $Q_{\Z_p E}(A,m) = 1$ now follows with
  Lemma~\ref{lem:rand_simple}.

  \smallskip

  Suppose now that $n \ge 2$.  By a reasoning very similar to the
  argument leading to \eqref{equ:A-A1-A2-passt}, we may assume that
  \[
    A = \oplus_{i=1}^n (A \cap V_i).
  \]
  Moreover, the induction base (i.e., the case $n=1$) shows that the
  $\Q_p E$-submodule $U$ of $V$ that is generated by some random
  elements $x_1, \ldots, x_m \in A$ projects onto each homogeneous
  component~$V_i$ of~$V$, almost surely. We conclude that $U = V$,
  almost surely.  The claim $Q_{\Z_p E}(A,m) = 1$ now follows with
  Lemma~\ref{lem:rand_simple}.
\end{proof}

\begin{thm}\label{thm:prop_lr_pvr}
  Let $p$ be an odd prime, and let $G$ be a finitely generated,
  virtually abelian pro-$p$ group. Then $G$ satisfies
  $\lr(G) = \pvr(G) = \dim(G)$.
\end{thm}

\begin{proof}
  Let $A \trianglelefteq_\mathrm{o} G$ be an abelian open normal
  subgroup, and set
  $K = \mathrm{C}_{G}(A) \trianglelefteq_\mathrm{o} G$ so that
  $A \le \mathrm{Z}(K)$.  Then $[K,K]$ is finite, by Schur's
  theorem~\cite[10.1.4]{Ro}.  Lemma~\ref{lem:fin_norm} shows that we
  may assume that $K$ is abelian and torsion-free.  Replacing $A$ by
  $K$ and inducting on $\lvert G:A \rvert$, we arrive without loss of
  generality at $A = \mathrm{C}_G(A)$ and $A$ being torsion-free.
  This means that $G/A$ acts faithfully on~$A \cong \Z_p^{\,d}$, for
  $d=\dim(A)$, and we proceed by induction on~$d$.

  For $d=1$, the finite $p$-group $G/A$ embeds into $\GL_1(\Z_p)$,
  which is implies that $G/A$ is trivial. Thus, $G$ is abelian and we
  already know that $\lr(G)=\pvr(G)=d=\dim(G)$ in this case, for
  instance, by Theorem~\ref{thm:uniform_lr_pvr}, part (1).

  Now suppose that $d\ge 2$.  Clearly, $\lr(G) = \dim(G) = d$ and
  $\pvr(G) \ge d$; compare with~\eqref{eq:lr_pvr}.  Hence it suffices
  to show that $Q(G,d)=1$.  We set
  \[
    \mathcal{E}=\{ (g_1,\ldots,g_d) \in G^{d} \mid \langle g_1,
    \ldots, g_d \rangle \le_\mathrm{o} G \}
  \]
  and prove below that
  \begin{equation} \label{equ:for-each-x} \mu_{G^d}\left(\mathcal{E}
      \cap \boldsymbol{x}A^d \right) = \mu_{G^d}(A^d) \qquad \text{for
      all} \quad \boldsymbol{x} = (x_1, \ldots, x_d) \in G^d.
  \end{equation}
  If $T$ is any transversal for $A$ in $G$, this implies that
  \[
    Q(G,d) = \mu_{G^d}(\mathcal{E}) = \sum\limits_{\boldsymbol{x}\in
      T^d} \mu_{G^d}\left(\mathcal{E} \cap \boldsymbol{x} A^d \right)
    = \sum\limits_{\boldsymbol{x}\in T^d} \frac{1}{\lvert G:A
      \rvert^d} =1,
  \]
  as wanted.

  \smallskip

  It remains to establish~\eqref{equ:for-each-x}.  We fix
  $\boldsymbol{x}=(x_1,\ldots,x_d)\in G^d$ and notice that we may
  assume that $G = \langle x_1,\ldots,x_d \rangle A$, simply by
  replacing $G$ by
  $\langle x_1,\ldots,x_d \rangle A \le_\mathrm{o} G$.  Furthermore,
  we may assume that $G$ is not abelian, by
  Theorem~\ref{thm:uniform_lr_pvr}, part~(1).

  We consider the $\Q_p$-vector space
  $V = \Q_p \otimes_{\Z_p} A \cong \Q_p^{\, d}$.  The finite $p$-group
  $G/A$ is non-trivial, and there exists $z \in G$ such that
  $\overline{z} = z A$ generates a cyclic subgroup of~$G/A$ that is
  central and has order~$p$.  Regarded as a
  $\Q_p \langle \overline{z} \rangle$-module, $V$ decomposes as a
  direct sum of two homogeneous components: $V = V_1 \oplus V_2$,
  where $\overline{z}$ acts trivially on $V_1 \cong \Q_p^{\, m_1}$ and
  where $V_2 \cong W^{\oplus m_2}$ is the direct sum of $m_2$ copies
  of the unique non-trivial irreducible
  $\Q_p \langle \overline{z}\rangle$-module~$W$, of
  $\dim_{\Q_p} W = p-1$, so that $\dim_{\Q_p} V_2 = m_2 (p-1)$.  Since
  $G/A$ acts faithfully on~$V$, we deduce that $G/A$ acts faithfully
  on $V_2$.  In particular, we obtain $m_2 \ge 1$; moreover, from
  $p \ge 3$ and \cite[Prop.~3.5]{Kl11} we deduce that
  \begin{multline} \label{equ:bound-for-max} \max \{ m_1, m_2 \} \le
    \max \{ d - m_2, m_2 \} \le d - m_2 \le d - r, \\ \text{where}
    \quad r = \mathrm{d}(G/A) < d.
  \end{multline}
  Finally, since $\overline{z}$ is central in $G/A$, the submodules
  $V_1$ and $V_2$ are invariant under the action of $G/A$.
  
  By the Burnside basis theorem, we may suppose that
  $\langle x_1 A, \ldots, x_r A \rangle = G/A$.  We put
  $\boldsymbol{x}' = (x_1, \ldots, x_r)$, and we show below that
  \begin{equation} \label{equ:verschobene-menge} \mu_{G^d}(\mathcal{E}
    \cap \boldsymbol{x} A^d) = \mu_{G^d}(\mathcal{E} \cap
    \boldsymbol{y} A^d) \text{\qquad for
      $\boldsymbol{y} = (\boldsymbol{x}',\boldsymbol{1}) =
      (x_1,\ldots,x_r,1,\ldots,1)$}.
  \end{equation}
  We set
  $\mathcal{E}_{\boldsymbol{x}} = \mathcal{E} \cap \boldsymbol{x}
  A^d$,
  $\mathcal{E}_{\boldsymbol{y}} = \mathcal{E} \cap \boldsymbol{y} A^d$
  and $E = G/A$ for short and notice that
  \begin{multline*}
    \mathcal{E}_{\boldsymbol{y}} \supseteq \{ (x_1 a_1, \ldots, x_r
    a_r, a_{r+1}, \ldots, a_d) \mid a_1, \ldots, a_d \in A \text{ such
      that} \\ a_{r+1}, \ldots, a_d \text{ generate an open
      $\Z_pE$-submodule of $A$} \}
  \end{multline*}
  Using Lemma~\ref{lem:rand_simple},
  Proposition~\ref{pro:after_tensor} and the bound in
  \eqref{equ:bound-for-max}, we see that $d-r$ random elements of $A$
  generate an open $\Z_p E$-submodule almost surely.  Hence
  \eqref{equ:verschobene-menge} implies that
  \[
    \mu_{G^d}(\mathcal{E}_{\boldsymbol{x}}) =
    \mu_{G^d}(\mathcal{E}_{\boldsymbol{y}}) \ge \mu_{G^d}(A^d) \cdot
    Q_{\Z_p E}(A,d-r) = \mu_{G^d}(A^d).
  \]
  The reverse inequality
  $\mu_{G^d}(\mathcal{E}_{\boldsymbol{x}}) \le
  \mu_{G^d}(\boldsymbol{x} A^d) = \mu_{G^d}(A^d)$ is obvious, and we
  arrive at~\eqref{equ:for-each-x}, as wanted.
   
  \smallskip
   
  It remains to justify \eqref{equ:verschobene-menge}.  Since
  $x_1 A, \ldots, x_r A$ generate $G/A$, there is, for each
  $i \in \{r+1, \ldots, d\}$, a group word $w_i$ in $r$ variables such
  that $w_i(\boldsymbol{x}') \, x_i \equiv_A 1$, and consequently
  \[
    w_i(x_1 a_1, \ldots, x_r a_r) \, x_i a_i \equiv_A 1 \qquad
    \text{for all $a_1, \ldots, a_d \in A$.}
  \]
  Fubini's Theorem (or rather a weak form of
  it) 
  yields
  \begin{multline*}
    \mu_{G^d}(\mathcal{E}_{\boldsymbol{x}}) = \int_{G^d}
    \chi_{\mathcal{E}_{\boldsymbol{x}}}(\mathbf{z}) \, \dif
    \mu_{G^d}(\mathbf{z}) = \int_{G^r} \left( \int_{G^{d-r}}
      \chi_{\mathcal{E}_{\boldsymbol{x}}}(\mathbf{z}_1,\mathbf{z}_2)
      \,\dif \mu_{G^{d-r}}(\mathbf{z}_2) \right) \,\dif
    \mu_{G^r}(\mathbf{z}_1) \\
    = \int_{\boldsymbol{x}' A^r} \left( \int_{G^{d-r}}
      \chi_{\mathcal{E}_{\boldsymbol{x}}}(\mathbf{z}_1,\mathbf{z}_2)
      \,\dif \mu_{G^{d-r}}(\mathbf{z}_2) \right) \,\dif
    \mu_{G^r}(\mathbf{z}_1) ,
  \end{multline*}
  where $\chi_{\mathcal{E}_{\boldsymbol{x}}}$ denotes the indicator
  function of the subset $\mathcal{E}_{\boldsymbol{x}}$ of~$G^d$.

  For each
  $\boldsymbol{z}_1 = (x_1a_1, \ldots, x_ra_r) \in \boldsymbol{x}'
  A^r$, the translation
  \[
    \varphi_{\boldsymbol{z}_1} \colon G^{d-r} \to G^{d-r}, \quad
    (g_i)_{i=r+1}^d \mapsto \bigl( w_i(\boldsymbol{z}_1) \, g_i
    \bigr)_{i=r+1}^d
  \]
  preserves the probability measure $\mu_{G^{d-r}}$, and clearly
  \[
    G^d \to G^d, \quad (\boldsymbol{z}_1, \boldsymbol{z}_2) \mapsto
    \bigl( \boldsymbol{z}_1,\boldsymbol{z}_2
    \varphi_{\boldsymbol{z}_1})
  \]
  maps $\mathcal{E}_{\boldsymbol{x}}$ bijectively to
  $\mathcal{E}_{\boldsymbol{y}}$.  This yields
  \begin{multline*}
    \mu_{G^d}(\mathcal{E}_{\boldsymbol{x}}) = \int_{\boldsymbol{x}'
      A^r} \left( \int_{G^{d-r}} \chi_{\mathcal{E}_{\boldsymbol{x}}}
      (\mathbf{z}_1,\mathbf{z}_2) \,\dif \mu_{G^{d-r}}(\mathbf{z}_2)
    \right) \,\dif \mu_{G^r}(\mathbf{z}_1) \\
    = \int_{\boldsymbol{x}' A^r} \left( \int_{G^{d-r}}
      \chi_{\mathcal{E}_{\boldsymbol{y}}} (\mathbf{z}_1,\mathbf{z}_2)
      \,\dif \mu_{G^{d-r}}(\mathbf{z}_2) \right) \,\dif
    \mu_{G^r}(\mathbf{z}_1) =
    \mu_{G^d}(\mathcal{E}_{\boldsymbol{y}}). \qedhere
  \end{multline*}
\end{proof}

\begin{proof}[Proof of Theorem~\ref{thm:uniform_lr_pvr}, part (2)]
  Let $G$ be a finitely generated virtually nilpotent pro-$p$ group,
  for a prime $p \ge 3$.  In particular, $G$ has finite (Pr\"ufer) rank
  and is $p$-adic analytic with associated $\Q_p$-Lie algebra
  $\mathcal{L}_{\Q_p}(G)$.  We choose $H \trianglelefteq_\mathrm{o} G$
  such that $H$ is nilpotent of class~$c$, say, and observe that
  $\mathcal{L}_{\Q_p}(G) = \mathcal{L}_{\Q_p}(H)$.  The torsion
  elements of $H$ form a finite characteristic subgroup of~$H$, and by
  Lemma~\ref{lem:fin_norm} we may assume that $H$ is torsion-free.

  We make use of the isolated lower central series
  \begin{equation} \label{equ:iso-low-central} H =
    \overline{\gamma}_1(H) \ge \overline{\gamma}_2(H) \ge \ldots \ge
    \overline{\gamma}_c(H) \ge \overline{\gamma}_{c+1}(H) = 1,
  \end{equation}
  a variant of the ordinary lower central series that is defined as
  follows.  For $1 \le i \le c + 1$, the subgroup
  $\overline{\gamma}_i(H)$ of $H$ is such that
  $\overline{\gamma}_i(H)/\gamma_i(H)$ is the (finite) torsion
  subgroup of $H/\gamma_i(H)$.  Then it is routine to check that
  \eqref{equ:iso-low-central} is a descending central series of fully
  invariant subgroups of $H$ such that each factor group
  $\overline{\gamma}_i(H) / \overline{\gamma}_{i+1}(H)$ is
  torsion-free, for $1 \le i \le c$; for instance, see \cite[Chap.~11,
  Lem.~1.8]{Pa77}.  Each factor group
  $\overline{\gamma}_i(H) / \overline{\gamma}_{i+1}(H)$ is a
  torsion-free abelian group of rank $d_i$, say, and hence isomorphic
  to $\Z_p^{\, d_i}$.  In particular, $\dim(H) = \sum_{i=1}^c d_i$ and
  \[
    \dim(G/\overline{\gamma}_2(H)) = d_1 = \dim (\mathcal{L}_{\Q_p}(G)
    / [\mathcal{L}_{\Q_p}(G), \mathcal{L}_{\Q_p}(G)]).
  \]
  It is well known and easy to verify that a subgroup
  $K \le_\mathrm{c} H$ is open in $H$ if and only if its image
  $K \overline{\gamma}_2(H) / \overline{\gamma}_2(H)$ is open in
  $H / \overline{\gamma}_2(H)$.  Hence Theorem~\ref{thm:prop_lr_pvr},
  applied to $G/\overline{\gamma}_2(H)$ yields
  \[
    \pvr(G) = \lr(G) = \mathrm{d}(\mathcal{L}_{\Q_p}(G)) = \dim
    (\mathcal{L}_{\Q_p}(G) / [\mathcal{L}_{\Q_p}(G),
    \mathcal{L}_{\Q_p}(G)]). \qedhere
  \]  
\end{proof}

\begin{proof}[Proof of Theorem~\ref{thm:pvr=1}]
  If $G$ has a finite normal subgroup $N \trianglelefteq_\mathrm{c} G$
  such that $G/N$ is procyclic and
  $\sum_{p \in \pi(G)} p^{-1} < \infty$, then Lemma~\ref{lem:fin_norm}
  and Theorem~\ref{thm:abelian_lr_equals_pvr} show that $\pvr(G) =
  \pvr(G/N) = \lr(G/N) = 1.$

  Now suppose that $\pvr(G)=1$. Since $\lr(G)\le \pvr(G)=1$, there is
  a normal open subgroup $A \trianglelefteq_\mathrm{o} G$ that is
  infinite procyclic.  In particular, $\pvr(A) = 1$ by
  Lemma~\ref{lem:opensub} and Theorem~\ref{thm:abelian_lr_equals_pvr}
  implies that $\sum_{p \in \pi(G)} p^{-1} < \infty$.  It remains to
  prove that there exists a finite normal subgroup
  $N \trianglelefteq_\mathrm{c} G$ such that $G/N$ is procyclic.

  We show below that, without loss of generality,
  \begin{equation} \label{equ:super-self-centralising}
    \mathrm{C}_G (A/M) = A \qquad \text{for every finite normal
      subgroup $M \trianglelefteq_\mathrm{c} G$ with
      $M \subseteq A$.}
  \end{equation}
  To finish the proof it suffices to show that~$A=G$.  For a
  contradiction, we suppose the contrary.  Passing to an open
  subgroup, if necessary, we may assume that $G/A \cong C_q$ has prime
  order~$q$.  We write $G = \langle z \rangle A$.  To arrive at a
  contradiction to \eqref{equ:super-self-centralising}, it suffices to
  show that $[G,A] = \langle [z,a] \mid a \in A \rangle$ is finite.

  The procyclic group $A$ decomposes as a cartesian product
  $A = \prod_{p \in \mathbb{P}} A_p$ of its Sylow pro-$p$ subgroups
  $A_p \trianglelefteq_\mathrm{c} G$.  We set
  \[
    P = \{ p \in \mathbb{P} \mid [G,A_p] \ne 1 \} = \{ p \in
    \mathbb{P} \mid G/A \text{ acts faithfully on } A_p \}
  \]
  so that $[G,A] \subseteq \prod_{p \in P} A_p$.
  For each $p \in P$, the group $G$ projects naturally onto
  \[
    H_p = \langle \tilde z_p \rangle A_p \cong \textstyle{ G /
    \prod_{\ell \ne p} A_\ell},
  \]
  where $A_p \trianglelefteq H_p$ with $H_p/A_p \cong C_q$ and
  $\tilde z_p$ acts on $A_p$ in the same way as $z$ does.  If $A_p$
  was infinite, i.e., if $A_p \cong \Z_p$, for any $p \in P$ then
  $H_p$ would have $\pvr(H_p) = 2$, by
  Lemma~\ref{lem:pvr-2-for-metacyclic-groups}, and this would
  contradict Lemma~\ref{lem:fin_norm}.  Hence $A_p$ is finite for all
  $p \in P$.  If $P$ was infinite, then $G$ would project onto
  \[
    \textstyle{G / \prod_{\ell \not\in P} A_\ell} \cong \langle \tilde z_P \rangle
    \prod_{p \in P} A_p = H_P
  \]
  and Lemma~\ref{lem:pvr-2-for-metacyclic-groups} would yield
  $\pvr(H_P) \ge 2$, in contradiction to Lemma~\ref{lem:fin_norm}.

  This shows that $\prod_{p \in P} A_p$ is finite, and thus $[G,A]$ is
  finite.

  \smallskip
  
  It remains to justify the extra
  assumption~\eqref{equ:super-self-centralising}.  Let
  $K = \mathrm{C}_G(A/M)$ for some finite normal subgroup
  $M \trianglelefteq_\mathrm{c} G$ with $M \subseteq A$.  By
  Lemma~\ref{lem:fin_norm}, there is no harm in working modulo $M$ so
  that we may suppose $M=1$.  Hence
  $K = \mathrm{C}_G(A) \trianglelefteq_\mathrm{o} G$ satisfies
  $A \le \mathrm{Z}(K)$.  By Schur's theorem~\cite[10.1.4]{Ro}, the
  commutator subgroup $[K,K]$ is finite and, again using
  Lemma~\ref{lem:fin_norm}, we may assume that $K$ is abelian.  For
  $p \in \mathbb{P}$, let $K_p$ denote the Sylow pro-$p$ subgroup
  of~$K$.  By Theorem~\ref{thm:abelian_lr_equals_pvr} the set
  $P = \{ p \in \mathbb{P} \mid \mathrm{d}(K_p) \ge 2 \}$ is finite
  and $\lr(K_p) \le 1$ for all $p \in \mathbb{P}$.  Hence
  $L = \prod_{p \in P} \{ g \in K \mid \exists k \in \N : g^{p^k} = 1
  \} \trianglelefteq_\mathrm{c} G$ is finite and, working modulo~$L$,
  we may assume that $K$ is procyclic.  Thus we can replace $A$ by $K$
  and by induction on $\lvert G:A \rvert$ we arrive at
  \eqref{equ:super-self-centralising}.
\end{proof}


\section{Groups with probabilistic virtual rank and lower rank far
  apart}
\label{sec:gaps}

In this section we manufacture semisimple profinite groups $G$ with
finite, but arbitrarily large gap between $\pvr(G)$ and $\lr(G)$.  For
profinite groups $G$ and $k \in \N_0$, we denote by $P(G,k)$ the
probability that $k$ random elements generate~$G$.

A classical result of Dixon~\cite{Dixon} states that
$P(\mathrm{Alt}(n),2) \to 1$ as $n \to \infty$.
In~\cite[Exam.~2]{KL}, Kantor and Lubotzky point out that
$\mathrm{d}(\mathrm{Alt}(n)^{\frac{n!}{8}})=2$ for all $n \ge 5$,
while, for each~$k \in \N$, one has
$P(\mathrm{Alt}(n)^{\frac{n!}{8}},k) \to 0$ as $n\to \infty$.  We
reproduce the proof of the latter assertion: Since $\mathrm{Alt}(n-1)$
embeds as a proper subgroup of index $n$ in $\mathrm{Alt}(n)$, it
follows that
\[
  P \bigl(\mathrm{Alt}(n)^{\frac{n!}{8}},k \bigr) \le \left( 1 -
    n^{-k}\right)^{\frac{n!}{8}} \le e^{-\frac{n!}{8 n^k}} \to
  0 \qquad \text{as $n\to \infty$,}
\]
where $e = \exp(1)$ denotes Euler's number.  In particular, it follows
that the semisimple profinite group
$G=\prod_{n\ge 5} \mathrm{Alt}(n)^{\frac{n!}{8}}$ has $\lr(G)=2$, but
$\pvr(G)=\infty$.

In preparation for our construction, we collect a few auxiliary
results.

\begin{prop}[{\cite[Prop.~9]{KL}}] \label{prop:Lub-Kant-Prop-9}
  Let $G$ be a non-abelian finite simple group, and let $m,k \in \N$.
  Then the group $G^m$ satisfies
  \[
    P(G^m,k) = P(G,k)^m \cdot \prod_{i=1}^{m-1} \left(1-
      \frac{i}{\delta_k(G)} \right),
  \]
  where $\delta_k(G)$ denotes the largest integer $d$ such that $G^d$
  is $k$-generated.
\end{prop}

\begin{lem}\label{lem:dist_m}
  For $k \in \N$ with $k\ge 3$, the
  following holds:
  \[
    \max_{1 \le m \le n!/8} \left(
      P(\mathrm{Alt}(n)^{m},k)-P(\mathrm{Alt}(n)^{m+1},k) \right)
    \;\to\; 0 \quad \text{as $n \to \infty$}.
  \]
\end{lem}

\begin{proof}
  Let $k \ge 2$ and, for convenience, suppose that $n \ge 7$ and write
  $A_n= \mathrm{Alt}(n)$.  Let $\varphi_k(A_n)$ denote the number of
  $k$-tuples generating $A_n$ so that
  $\varphi_k(A_n) = P(A_n,k) \lvert A_n \rvert^k$, and let
  $\delta_k(A_n)$ be the largest integer $d$ such that $A_n^{\,d}$ is
  $k$-generated so that
  \[
    \delta_k(A_n) = \frac{\varphi_k(A_n)}{\lvert
      \mathrm{Aut}(A_n)\rvert} = \frac{P(A_n,k) (n!/2)^k}{n!} =
    \frac{P(A_n,k) (n!)^{k-1}}{2^k};
  \]
  compare with~\cite[Cor.~7]{KL}.  Using
  Proposition~\ref{prop:Lub-Kant-Prop-9}, we obtain, for $1 \le m \le n!/8$,
  \begin{multline*}
    P(A_n^{\, m},k) - P(A_n^{\,m+1},k) = P(A_n^{\, m},k) - P(A_n^{\,
      m},k)\cdot P(A_n,k) \cdot \left(1-
      \frac{m}{\delta_k(A_n)} \right) \\
    = \frac {2^km}{(n!)^{k-1}} - \left( \bigl(1 - P(A_n^{\,m},k)
      \bigr) \frac {2^km}{(n!)^{k-1}} - \bigl( 1- P(A_n,k) \bigr)
      P(A_n^{\,m},k) \right).
  \end{multline*}
  The claim now follows from
  \begin{equation} \label{equ:both-terms-tend-to-0}
    \frac {2^km}{(n!)^{k-1}} \le \frac{2^{k-3}}{(n!)^{k-2}} \to 0
    \qquad \text{and} \qquad 1 - P(A_n,k) \to 0 \qquad \text{as
      $n \to \infty$.} \qedhere
  \end{equation}
\end{proof}

\begin{prop} \label{pro:pvr-lr-arbitrarly-large}
  For each $k \in \N$ with $k \ge 3$, there exist sequences
  $(n_i)_{i\in\N}$, $(m_i)_{i\in \N}$ of positive integers, with
  $n_1 < n_2 < \ldots$, such that the profinite group
  \[
    G = \prod_{i \in \N} \mathrm{Alt}(n_i)^{m_i}
  \]
  satisfies: $\mathrm{d}(G)= \lr(G)=2$, $Q(G,k)=0$ and $Q(G,2k)=1$.

  In particular, this implies that $k-1 \le \pvr(G)-\lr(G) \le 2k-2$.
\end{prop}

\begin{proof}
  Let $k \in \N$ with $k \ge 3$.  Below we construct sequences
  $(n_i)_{i \in \N}$ and $(m_i)_{i \in \N}$ of positive integers, with
  $n_1 < n_2 < \ldots$ and $m_i \le n_i!/8$ for all $i \in \N$, such
  that
  \begin{equation} \label{equ:Landau-estimate}
    P(\mathrm{Alt}(n_N)^{m_N},k) = 1- N^{-1} + O(N^{-2}) 
  \end{equation}
  for $N \in \N$, where the usual conventions regarding the Landau
  symbol apply.
  
  We already saw that $G = \prod_{i \in \N} \mathrm{Alt}(n_i)^{m_i}$
  satisfies $\mathrm{d}(G)= \lr(G)=2$.  In order to establish that
  $Q(G,k)=0$, we consider a subgroup
  $H_1 = \langle x_1, \ldots, x_k \rangle$ that is generated by $k$
  random elements $x_1, \ldots, x_k$.  From
  \eqref{equ:Landau-estimate} we infer that
  \[
    \sum_{i \in \N}
    \mathrm{Prob}(\textup{`$H_1$ fails to project surjectively onto
      $\mathrm{Alt}(n_i)^{m_i}$'}) = \sum_{N \in \N} \frac{1}{N} +
    O(1)
  \]
  diverges to infinity, and the Borel--Cantelli Lemma implies that
  $H_i$ fails to project surjectively onto $\mathrm{Alt}(n_i)^{m_i}$
  for infinitely many $i \in \N$, almost surely.  Hence
  $\lvert G : H_1 \rvert = \infty$ and $H_1$ is not open in~$G$,
  almost surely.  In order to establish that $Q(G,2k)=1$, we consider
  instead a subgroup $H_2 = \langle y_1, \ldots, y_{2k} \rangle$ that
  is generated by $2k$ random elements $y_1, \ldots, y_{2k}$ and also
  $H_{2,1} = \langle y_1, \ldots, y_k \rangle$,
  $H_{2,2} = \langle y_{k+1}, \ldots, y_{2k} \rangle$.  Now
  \eqref{equ:Landau-estimate} and the fact that $H_{2,1}$ and $H_{2,2}$ are generated by disjoint collections of random elements, shows that
 \begin{align*}
   & \sum_{i \in \N}
   \mathrm{Prob}(\textup{`$H_2$ fails to project surjectively onto
     $\mathrm{Alt}(n_i)^{m_i}$'}) \\
   &\;\; \le \sum_{i \in \N} \mathrm{Prob}(\textup{`Both,
     $H_{2,1}$ and $H_{2,2}$ fail to project surjectively onto
     $\mathrm{Alt}(n_i)^{m_i}$'}) \\
   & \;\; = \sum_{N \in \N} \frac{1}{N^2} + O(1) < \infty.
 \end{align*}
 Hence the Borel--Cantelli Lemma 
 implies that $H_2$ projects surjectively onto
 $\mathrm{Alt}(n_i)^{m_i}$ for all but finitely many $i \in \N$,
 almost surely.  We deduce that $H_2$ contains
 $\prod_{i \ge j} \mathrm{Alt}(n_i)^{m_i}$ for some $j \in \N$ so that
 $H_2$ is open in $G$, almost surely.

 \smallskip

 It remains to construct suitable sequences $(n_i)_{i \in \N}$ and
 $(m_i)_{i \in \N}$.  For this is suffices to prove: for every
 $N \in \N$ there exists $n_0 \in \N$ such that for all $n \in \N$
 with $n \ge n_0$ there exists $m \in \N$ with $m \le n!/8$ such that
 \eqref{equ:Landau-estimate} holds for $(n_N,m_N) = (n,m)$.  Let
 $N \in \N$.  Due to Dixon's theorem and \cite[Exam.~2]{KL}, which
 were already discussed, there exists $\tilde{n}_0\in \N$ such that
 \[
   P(\mathrm{Alt}(n)^{\frac{n!}{8}},k) < 1- N^{-1} <
   P(\mathrm{Alt}(n),k) \qquad \text{for all $n\ge \tilde{n}_0$.}
 \]
 Furthermore, Lemma~\ref{lem:dist_m} and the first assertion in
 \eqref{equ:both-terms-tend-to-0} show: there exists $n_0 \in \N$ with
 $n_0 \ge \tilde{n}_0 $ such that for all $n,m \in \N$ with
 $n \ge n_0$ and $m \le n!/8$,
 \[
   P(\mathrm{Alt}(n)^{m},k)-P(\mathrm{Alt}(n)^{m+1},k)< N^{-2}.
 \]
 This yields: for each $n \in \N$ with $n \ge n_0$, there exists
 $m \in \N$ with $m \le n!/8$ such that
 \[
   \left \lvert P(\mathrm{Alt}(n)^m,k) - ( 1 - N^{-1}) \right \rvert <
   N^{-2}. \qedhere
 \]
\end{proof}


\end{document}